\documentclass[12pt]{article}
\usepackage{amssymb}
\usepackage{amsmath}
\usepackage{bm}
\usepackage{dsfont}
\usepackage{tikz}
\usepackage{pgfplots}
\usepackage[round]{natbib}
\usepackage{xcolor}
\usepackage[colorlinks=true,linkcolor=blue,citecolor=blue,urlcolor=blue]{hyperref}

\newcommand{\eg}{\textit{e.g.}}
\newcommand{\ie}{\textit{i.e.}}
\newcommand{\ap}{\textit{a priori}}
\newcommand{\PP}{\mathbb P}
\newcommand{\QQ}{\mathbb Q}
\newcommand{\tr}{\mathrm{tr}}
\newcommand{\EE}{{\mathbb E}}
\newcommand{\IH}{I_{\Hcal}}
\newcommand{\KA}{K_{\mathrm{App}}}
\newcommand{\eA}{\eta_{\mathrm{App}}}
\def\TApp{T_{\mathrm{App}}}
\newcommand{\bX}{\bm{X}}
\newcommand{\bY}{\bm{Y}}
\newcommand{\bZ}{\bm{Z}}
\newcommand{\bW}{\bm{W}}
\newcommand{\RR}{{\mathbb R}}
\def\Acal{\mathcal A}
\def\Xcal{\mathcal X}
\def\Hcal{\mathcal H}
\def\Fcal{\mathcal F}
\def\Pcal{\mathcal P}
\def\Ncal{\mathcal N}
\def\Kcal{\mathcal K}
\def\MMD{{\rm MMD}}
\def\var{{\rm var}}

\usepackage{amsthm}
\newtheorem{corollary}{Corollary}
\newtheorem{lemma}{Lemma}
\newtheorem{theorem}{Theorem}

\title{Minimax Optimality of the Moderated MMD and Empirical Moderated MMD Based Two-Sample Test}
\author{Tong Li and Ming Yuan\\
Columbia University}
\date{}

\begin{document}
\maketitle

\begin{abstract}
In this paper, we consider the moderated MMD-based two-sample test. An important quantity called {\it maximal marginal degrees of freedom} is introduced. Similar in spirit to the effective degrees of freedom, the maximal marginal degrees of freedom can also represent the complexity of the reproducing kernel Hilbert space. In this work, it plays an important role in the following two aspects. First, it controls the variance of the moderated MMD-based test statistic and therefore determines whether the minimax optimality can be attained. Second, it determines how many samples are required to make the empirical moderated kernel sufficiently close to the moderated kernel. We show that under proper assumption of the maximal marginal degrees of freedom, the moderated MMD-based two-sample test is minimax optimal, and present a condition on the size of the empirical moderated kernel so that the associated test is minimax optimal as well. Adaptive tests are proposed, which achieve an almost optimal rate without having to know the regularity condition of the underlying distributions. All tests are performed using the permutation approach with Monte Carlo approximation so that the type I error rate is controlled rigorously. The number of required Monte Carlo samples is also provided.
\end{abstract}

\section{Introduction}\label{intro}
In recent years, nonparametric statistical inferences based on reproducing kernel Hilbert space (RKHS) have drawn much attention due to the rich machinery of RKHS. The maximum mean discrepancy (MMD) based nonparametric test is one such example. MMD is defined as the largest difference in expectations over functions in the unit ball of the RKHS. It is closely related to the so-called kernel (mean) embedding, which maps a probability distribution to an element in the RKHS and can be viewed as a generalization of the canonical feature mapping. As long as kernel embeddings exist, MMD is nothing else but the distance between kernel embeddings. Because of that, MMD has a very simple expression based on expectations of the reproducing kernel \citep{gretton2012kernel}, which can be viewed as the generalized kernel trick. This generalized kernel trick brings about straightforward estimators of MMD or squared MMD, usually in U-statistic or V-statistic types, as test statistics. It is one of the key factors contributing to the popularity of MMD-based nonparametric test.

One of the fundamental problems in MMD-based hypothesis testing is kernel selection, as the choice of kernel can have a major impact on the performance of the associated test. Various methods of kernel selection have been proposed. See, \eg, \citet{gretton2012kernel, gretton2012optimal, sutherland2016generative}, where the asymptotic power is used as the kernel selection criterion, and it is assumed explicitly or implicitly that the alternative hypothesis is fixed or locally departured from the null hypothesis. Compared with that, \citet{fromont2012kernels,fromont2013two}, \citet{balasubramanian2021optimality}, \citet{li2024optimality} and \citet{schrab2021mmd} adopt the minimax framework to characterize the statistical performance of the MMD-based tests. Similarly, see \citet{albert2022adaptive,kim2022minimax}, where the minimax framework is also considered for kernel selection of the independence test based on the Hilbert-Schmidt Independence Criterion (HSIC).

There is an extensive literature on the minimax framework of hypothesis testing. See, \eg, \citet{ingster1982minimax,ingster1986asymptotic,ingster1987minimax,ingster1993asymptotically,ingster1995minimax,ingster2000adaptive,ermakov1991minimax,spokoiny1996adaptive,ingster1998minimax,ingster2000minimax,ingster2003nptest,lepski1999minimax,baraud2002non}. One of the key distinctions between fixed or locally departured alternative and the minimax framework is that a composite alternative hypothesis is considered in the minimax framework.  Oftentimes, distributions in the composite alternative hypothesis are allowed to deviate from the null hypothesis in all directions. Thus, the minimax framework is nonparametric in nature. Accordingly, {\it uniform} control of type II error rates under all distributions in the alternative hypothesis is required to define a consistent test there.

In this work, we focus on the minimax two-sample test. We consider the moderated MMD-based approach that was originally proposed in \citet{balasubramanian2021optimality} for the purpose of one-sample test and generalize it to the two-sample test. The modated MMD is a special case of MMD associated with the so-called moderated kernel and kernel selection is achieved by tuning the moderation parameter.

We introduce a quantity called {\it maximal marginal degrees of freedom}, which can represent the size/complexity of the RKHS and is similar in spirit to the so-called effective degrees of freedom or effective dimension. As effective degrees of freedom or effective dimension can control the variance of the estimator in kernel regularized regression \citep{wahba1990spline,caponnetto2007optimal}, the maximal marginal degrees of freedom can control the variance of moderated MMD-based test statistic. We show that under proper assumption about the maximal marginal degrees of freedom, the moderated MMD-based test with a carefully chosen moderation parameter is minimax optimal.

However, the exact expression of the moderated kernel involves the covariance operator $C_K$ and is hard to obtain in practice. To solve this problem, we approximate the covariance operator by the empirical covariance operator $\hat{C}_K$ using samples from a general reference measure, and hence propose the empirical moderated MMD-based test. We derive an exact expression of the new test statistic, and show that as long as the number of samples for $\hat{C}_K$ is large enough, the new test can be minimax optimal as well. An important tool we use is a Bernstein-type inequality for the empirical covariance operator. A similar idea of using empirical covariance operator was considered in \citet{harchaoui2009kernel}. The main difference is that the empirical covariance operator was constructed using samples from the two populations there, and the test was not evaluated under the minimax framework.

For the second time in this work, the maximal marginal degrees of freedom plays an indispensable role. It is the main factor that determines the required size of the empirical covariance operator.
Indeed, similar idea of using $\hat{C}_K$ to approximate $C_K$ has appeared in the area of kernel regularized regression. See, \eg, \citet{bach2013sharp}, where a random subset of columns of the kernel matrix is selected to do low rank approximation of the kernel matrix. Even though the author mainly considered fixed design throughout that paper, the idea of random subset approximation is essentially the same with using $\hat{C}_K$ to approximate $C_K$.
Moreover, a similar notion of maximal marginal degrees of freedom was introduced in \citet{bach2013sharp} and observed to be the main factor determining how large the subset has to be in order for the predictive performance not to be weakened too much by the approximation. The only difference between the maximal marginal degrees of freedom introduced there and the one considered in this paper lies in fixed design: when the notion of maximal marginal dof in \citet{bach2013sharp} is generalized naturally to the setting of random design, that notion is identical to the maximal marginal degrees of freedom introduced in this paper.

For both the moderated MMD and the empirical moderated MMD-based tests, the proper choice of moderation parameter relies on the regularity assumption of the alternative hypothesis. To address this issue, we propose corresponding adaptive tests and show that they can exhibit almost optimal performance in the minimax framework.

For all proposed non-adaptive or adaptive tests, we use a permutation test with Monte Carlo approximation to determine the rejection region or threshold, and we actually prove their minimax optimality with this procedure. This procedure ensures that the type I error rate is controlled at $\alpha$ rigorously rather than asymptotically. Moreover, we no longer have to derive the distribution of the test statistic under the null hypothesis. This is particularly beneficial to the adaptive tests as their distributions under the null hypothesis are hard to obtain even asymptotically.

We also include results of some numerical experiments at the end of this paper to demonstrate the merits of our work.

\section{Background}
\subsection{Reproducing Kernel Hilbert Space and Covariance Operator}
Let $\Xcal$ be the sample space and $K$ be a positive definite kernel on $\Xcal$. The Moore-Aronszajn Theorem indicates that there exists a unique reproducing kernel Hilbert space (RKHS) whose reproducing kernel is $K$. Denote the RKHS by $\Hcal(K)$. Throughout this paper, we shall assume the reproducing kernel $K$ is bounded, namely, $\|K\|_{\infty}:=\sup_{x,x'\in\Xcal}K(x,x')=\sup_{x}K(x,x)<\infty$. 

Let $\rho$ be a general probability measure on $\Xcal$. Use $K_x$ to denote the canonical feature map, namely, $f(x)=\langle K_x,f\rangle_K$ for any $f\in\Hcal(K)$. Based on the boundedness assumption of $K$, for any $f\in\Hcal(K)$, 
$\|f\|_{L_2(\rho)}^2<\infty$.
Thus, $\Hcal(K)$ can be embedded in $L_2(\rho)$. The boundedness assumption of $K$ also ensures that the covariance operator $C_K$: $\Hcal(K)\rightarrow \Hcal(K)$ such that $\langle f, C_Kg\rangle_K=\int_{\Xcal} f(x)g(x)d\rho(x),\ \forall f,g\in\Hcal(K)$
is well-defined. It is a linear, bounded, self-adjoint, positive semidefinite operator. It is also a trace class operator with trace norm being $\tr(C_K)=\int K(x,x)d\rho(x)<\infty$. It can be expressed equivalently as $C_K=\int_{x\in\Xcal}K_x\otimes K_xd\rho(x)$. 

Let $\lambda_1\geq\lambda_2\geq \cdots\geq \lambda_k\geq \cdots>0$ be all non-zero eigenvalues of $C_K$. We assume that there are infinitely many non-zero eigenvalues so that $\Hcal(K)$ is infinite-dimensional. Moreover, we assume $\lambda_k$ decays in polynomial rate:
$\lambda_k\asymp k^{-2s}$.
Then, the boundedness assumption of $K$ requires $2s>1$ considering that $\tr(C_K)=\sum_{k}\lambda_k\asymp \sum_k k^{-2s}<\infty$.
Essentially, the decay rate of $\lambda_k$ depicts the size or complexity of $\Hcal(K)$. The faster $\lambda_k$ decays, the smaller $\Hcal(K)$ is.

The covariance operator $C_K$ can be approximated by the empirical covariance operator $\hat{C}_K$ defined in the following way. Suppose $W_1,\ldots,W_L$ are independent random samples drawn from $\rho$ and let $\hat{C}_K$ be the linear operator on $\Hcal(K)$ such that $
\langle f, \hat{C}_Kg\rangle_K=L^{-1}\sum_{l=1}^L f(W_l)g(W_l),\ \forall f,g\in\Hcal(K)$
or equivalently, $\hat{C}_K=L^{-1}\sum_{l=1}^L K_{W_l}\otimes K_{W_l}$. 

\subsection{Two-Sample Test and the Minimax Framework}\label{sec:minimax_two_sample_test}
Given independent samples $X_1,\ldots,X_n\sim\PP$ and $Y_1,\ldots,Y_m\sim \QQ$, the goal of any two-sample test is to decide if the two populations are the same, namely, if $H_0:\PP=\QQ$ holds.

In this work, we focus on the nonparametric setting. Specifically, we shall consider probability distributions that are absolutely continuous with respect to the general reference measure $\rho$ and denote $d\PP/d\rho$ and $d\QQ/d\rho$ by $p$ and $q$ respectively. 

Moreover, we assume the densities satisfy certain regularity condition. 
For any $f\in L_2(\rho)$ and $R\geq 0$, define the approximation error as $\Acal(f,R):=\inf_{\|f_R\|_K\leq R}\|f-f_R\|_{L_2(\rho)}^2$. Given $f$, the decay rate of $\Acal(f,R)$ as $R$ increases represents the closeness of $f$ to $\Hcal(K)$: the faster $\Acal(f,R)$ decays, the closer $f$ is to $\Hcal(K)$. It is a very intuitive characterization of the regularity condition. Let $\Fcal(\theta,M)$ be the subset of $L_2(\rho)$ defined as follows: $\Fcal(0,M)=\{f\in L_2(\rho):\|f\|_K\leq M\}$ and for $\theta>0$, $\Fcal(\theta,M)=\{f\in L_2(\rho): \Acal(f,R)\leq M^2R^{-2/\theta}\}$, functions that can be approximated by $\Hcal(K)$ in polynomial rate $2/\theta$.

The decay rate of approximation error is also closely related to the so-called interpolation space. See, \eg, \citet{smale2003estimating,cucker2007learning} for more details.

In addition to the regularity assumption, we shall assume that the $L_2(\rho)$ norms of the densities are not too large and the $L_2(\rho)$ distance between the densities is bounded below by $\Delta>0$. 
For some $\theta\geq 0$ and $M>0$, we define the $\Pcal(\Delta,\theta,M)$ as the collection of pairs of distributions $(\PP,\QQ)$ satisfying 
\[
\|p-q\|_{L_2(\rho)}\geq \Delta,\quad p-q\in \Fcal(\theta,M),\quad \|p\|_{L_2(\rho)},\|q\|_{L_2(\rho)}\leq M.
\]
Hence, the minimax two-sample test problem is formulated precisely as
\begin{align}\label{formulation:two_sample_test}
	H_0:\PP=\QQ\qquad \text{against}\qquad H_1:(\PP,\QQ)\in \Pcal(\Delta,\theta,M).
\end{align}

In the minimax framework, the statistical performance of any random or non-random two-sample test $\Phi=\Phi(X_1,\ldots,X_n,Y_1,\ldots,Y_m)$: $\Xcal^{n+m}\rightarrow [0,1]$ under the alternative hypothesis is represented by
$\inf_{(\PP,\QQ)\in\Pcal(\Delta,\theta,M)}\EE \Phi$. With regularity assumption remaining the same, the farther away $p$ and $q$ are, the easier it is to distinguish $\PP$ and $\QQ$. Hence for any $\Phi$, the detection boundary is defined as the smallest distance between $p$ and $q$ such that the type II error rate is controlled at $\beta$, namely,$
\Delta_{\min}(\Phi;\beta):=\inf\left\{\Delta>0: \inf\nolimits_{(\PP,\QQ)\in\Pcal(\Delta,\theta,M)}\EE \Phi\geq 1-\beta\right\}$. Accordingly, the minimum detection boundary for the overall two-sample testing problem is defined as the smallest distance between $p$ and $q$ such that the type II error rate can be controlled at $\beta$ by some $\alpha$-level test, $\Delta_{\min}(\alpha,\beta):=\inf\left\{\Delta_{\min}(\Phi;\beta):\EE_{H_0}\Phi\leq \alpha\right\}$.
Similar quantity is called minimax separation rate or minimax rate of testing in \citet{baraud2002non,fromont2013two,schrab2021mmd} and minimum separation in \citet{kim2022minimax}. For an $\alpha$-level test $\Phi$, it is called minimax (rate) optimal if its detection boundary is in the same order with the minimum detection boundary for every finite sample case, namely, $\Delta_{\min}(\Phi;\beta)\lesssim \Delta_{\min}(\alpha,\beta)$. The minimum detection boundary is a natural generalization of the so-called critical radius \citep{ingster1993asymptotically}, and the difference is that the critical radius is about asymptotics, while detection boundary applies to every finite sample case. However, oftentimes asymptotic results can be deduced from finite sample results directly.

\subsection{Maximum Mean Discrepancy and Kernel Embedding}\label{sec:MMD}
For a probability distribution $\PP$, the kernel embedding of $\PP$ in $\Hcal(K)$ is a function $\mu_{\PP}\in\Hcal(K)$ such that $\langle f,\mu_{\PP}\rangle_K=\EE_{\PP}f(X)$ for any $f\in\Hcal(K)$. The boundedness assumption of the reproducing kernel is sufficient to ensure the existence of $\mu_{\PP}$ for any distribution $\PP$. See, \eg, \citet{sriperumbudur2010hilbert,gretton2012kernel}. Then maximum mean discrepancy can be expressed equivalently as the distance between kernel embeddings: $\MMD^2(\PP,\QQ)=\sup_{\|f\|_K\leq 1}\langle\mu_{\PP}-\mu_{\QQ},f\rangle_K^2=\|\mu_{\PP}-\mu_{\QQ}\|_K^2$. Moreover, the squared MMD has a rather simple expression based on expectations of the reproducing kernel, which can be viewed as the generalized kernel trick:
\[
\MMD^2(\PP,\QQ)=\EE K(X,X')-2\EE K(X,Y)+\EE K(Y,Y'),
\] 
where $X,X'\sim\PP$, $Y,Y'\sim\QQ$ are independent random variables. See, \eg, Lemma 6 in \citet{gretton2012kernel}. The generalized kernel trick immediately suggests the following unbiased estimator of $\MMD^2(\PP,\QQ)$ in U-statistic type:
\[
U_{n,m}=\frac{1}{n(n-1)}\sum\limits_{1\leq i\neq j\leq n}K(X_i,X_j)-\frac{2}{mn}\sum\limits_{i=1}^n\sum\limits_{j=1}^m K(X_i,Y_j)+\frac{1}{m(m-1)}\sum\limits_{1\leq i\neq j\leq m}K(Y_i,Y_j).
\]

	\section{Moderated MMD and Empirical Moderated MMD}
\subsection{Moderated MMD Is a Special Case of MMD}
Although the moderated MMD was proposed for the purpose of one-sample test, it can be generalized to the two-sample case naturally. For any $\lambda>0$, define the  moderated MMD as
\[
\eta_{\lambda}(\PP,\QQ):=\sup\nolimits_{\|f\|_{L_2(\rho)}^2+\lambda\|f\|_K^2\leq 1}[\EE_{\PP}f(X)-\EE_{\QQ}f(Y)]=\sup\nolimits_{\langle f,(C_K+\lambda\IH)f\rangle_K \leq 1}[\EE_{\PP}f(X)-\EE_{\QQ}f(Y)].
\]
Here, $\IH$ represents the identity mapping from $\Hcal(K)$ to itself. Define the moderated kernel $K_{\lambda}$ as 
\[K_{\lambda}(x,x'):=\langle K_x,(C_K+\lambda\IH)^{-1}K_{x'}\rangle_K,\ \forall x,x'\in\Xcal.\]
Then $K_{\lambda}$ is ensured to be a positive definite kernel. As noted in \citet{balasubramanian2021optimality}, the moderated MMD is a special case of MMD associated with the moderated kernel, namely, 
\begin{align}\label{property:equivalence}
	\eta_{\lambda}(\PP,\QQ)=\MMD_{K_{\lambda}}(\PP,\QQ).
\end{align}
This result follows directly from the following lemma.

\begin{lemma}\label{lem:newRKHS}
	For any $\lambda>0$, the reproducing kernel Hilbert space $\Hcal(K_{\lambda})$ is $\Hcal(K)$ associated with the following inner product: $
	\langle f,g\rangle:=\left\langle f,(C_K+\lambda\IH)g\right\rangle_K,\ \forall f,g\in\Hcal(K)$.
	More precisely, let $T$ be the identity mapping from $\Hcal(K_{\lambda})$ to $\Hcal(K)$, and then
	\begin{enumerate}
		\item $\langle f,g\rangle_{K_{\lambda}}=\left\langle Tf,(C_K+\lambda\IH)Tg\right\rangle_K,\ \forall f,g\in\Hcal(K_{\lambda})$;
		\item the canonical feature map of any $x\in\Xcal$ in $\Hcal(K_{\lambda})$ is $K_x(\lambda)=T^{-1}(C_K+\lambda\IH)^{-1}K_x$;
		\item the kernel embedding of any distribution $\PP$ in $\Hcal(K_{\lambda})$ is $\tilde{\mu}_{\PP}=T^{-1}(C_K+\lambda\IH)^{-1}\mu_{\PP}$;
		\item the covariance operator on $\Hcal(K_{\lambda})$ is $C_{K_{\lambda}}=T^{-1}(C_K+\lambda\IH)^{-1}C_KT$.
	\end{enumerate} 
\end{lemma}

Based on (\ref{property:equivalence}), general results applicable to the maximum mean discrepancy should apply to the moderated MMD as well. In particular, denote the kernel embeddings of $\PP$ and $\QQ$ in $\Hcal(K_{\lambda})$ with $\tilde{\mu}_{\PP}$ and $\tilde{\mu}_{\QQ}$ and let $X,X'\sim\PP$, $Y,Y'\sim\QQ$ be independent random variables. Then as stated in Section \ref{sec:MMD}, $\eta_{\lambda}^2(\PP,\QQ)$ exhibits the following equivalent expression:
\begin{align}\label{expr:M3D}
	\eta_{\lambda}^2(\PP,\QQ)=\left\|\tilde{\mu}_{\PP}-\tilde{\mu}_{\QQ}\right\|_{K_{\lambda}}^2=\EE K_{\lambda}(X,X')-2\EE K_{\lambda}(X,Y)+\EE K_{\lambda}(Y,Y').
\end{align}

This equivalent expression of $\eta_{\lambda}^2(\PP,\QQ)$ immediately suggests the estimator in U-statistic type:
\[
\widehat{\eta_{\lambda}^2}=\frac{1}{n(n-1)}\sum\limits_{1\leq i\neq j\leq n}K_{\lambda}(X_i,X_j)-\frac{2}{mn}\sum\limits_{i=1}^n\sum\limits_{j=1}^m K_{\lambda}(X_i,Y_j)+\frac{1}{m(m-1)}\sum\limits_{1\leq i\neq j\leq m}K_{\lambda}(Y_i,Y_j).
\]

\subsection{Empirical Moderated MMD}
In order to perform the $\widehat{\eta_{\lambda}^2}$ based two-sample test, it is necessary to obtain the exact expression of $K_{\lambda}$. In the expression of the moderated kernel, there involves the operator $(C_K+\lambda\IH)^{-1}$. Theoretically, $K$ is the reproducing kernel selected by the practitioner and $\rho$ is the general reference measure known to or specified by the practitioner. Hence $(C_K+\lambda\IH)^{-1}$ as well as the exact expression of $K_{\lambda}$ can be obtained. For example, let $\{(\lambda_k,\phi_k(\cdot))\}_k$ represent all  eigenvalue-eigenfunction pairs of $C_K$, then $K_{\lambda}(x,x')=\sum_k\frac{\lambda_k}{\lambda_k+\lambda}\phi_k(x)\phi_k(x')$. However, in practice, the exact spectral decomposition of $C_K$ as well as the exact expression of $K_{\lambda}$ is hard to obtain in most cases. A general solution to this issue is to approximate the covariance operator $C_K$ by the empirical covariance operator $\hat{C}_K$. Accordingly, we define the empirical moderated kernel $\KA$ and the empirical moderated MMD $\eA$ by replacing $C_K$ in the expressions of $K_{\lambda}$ and $\eta_{\lambda}$ with $\hat{C}_K$: 
\begin{align*}
	&\KA(x,x'):=\langle K_x,(\hat{C}_K+\lambda\IH)^{-1}K_{x'}\rangle_K,\\ &\eA(\PP,\QQ):=\sup\nolimits_{\left\langle f,\left(\hat{C}_K+\lambda\IH\right)f\right\rangle_K\leq 1}\left[\EE_{\PP}f(X)-\EE_{\QQ}f(Y)\right].
\end{align*}
We emphasize that $W_1,\ldots,W_L$ in the empirical covariance operator are independent of $X_i$'s and $Y_j$'s from the two populations.
Based on a lemma similar to Lemma \ref{lem:newRKHS}, $\eA$ is a special case of MMD associated with the reproducing kernel $\KA$. Let $\bW_L:=(W_1,\cdots,W_L)$. Then similarly to (\ref{expr:M3D}),
\[
\eA^2(\PP,\QQ)=\EE \left[\KA(X,X')|\bW_L\right]-2\EE \left[\KA(X,Y)|\bW_L\right]+\EE \left[\KA(Y,Y')|\bW_L\right],
\]
and an unbiased estimator of $\eA^2(\PP,\QQ)$ is proposed as
\begin{align*}
\widehat{\eA^2}=&\frac{1}{n(n-1)}\sum\limits_{1\leq i\neq j\leq n}\KA(X_i,X_j)-\frac{2}{mn}\sum\limits_{i=1}^n\sum\limits_{j=1}^m \KA(X_i,Y_j)\\&+\frac{1}{m(m-1)}\sum\limits_{1\leq i\neq j\leq m}\KA(Y_i,Y_j).
\end{align*}

We first focus on the computational aspect of $\widehat{\eA^2}$ by deriving an exact expression of $\KA$. 
\begin{lemma}\label{lem:exact_exp_KA}
	Let $K(\bW_L,\bW_L)=\left[K(W_{l_1},W_{l_2})\right]_{1\leq l_1,l_2\leq L}$ be the gram matrix and $K(x',\bW_L)=[K(x',W_1),\ldots,K(x',W_L)]$, $K(\bW_L,x)=[K(W_1,x),\ldots,K(W_L,x)]^{\mathsf{T}}$. Then for any $x,x'\in\Xcal$,
	\[
	\KA(x,x')=\lambda^{-1}K(x,x')-\lambda^{-1}L^{-1}K(x',\bW_L)(L^{-1}K(\bW_L,\bW_L)+\lambda I)^{-1}K(\bW_L,x).
	\]
\end{lemma}

\section{Permutation Test and Monte Carlo Approximation}\label{sec:permutation}

In this section, we formally describe the permutation test and the Monte Carlo approximation for any two-sample test statistic, and then present some general statistical properties under the null and the alternative hypotheses.

Let $N=n+m$. For $1\leq i\leq N$, $Z_i=X_i$ for $i\leq n$ and $Z_i=Y_{i-n}$ for $i\geq n+1$. Let $\bX_n=(X_1,\ldots,X_n)$, $\bY_m=(Y_1,\ldots,Y_m)$, and $\bZ_N=(Z_1,\ldots,Z_N)$ . Let $\sigma$ be a permutation of $\{1,2,\ldots,N\}$. Namely, $\sigma$ is a function from $\{1,2,\ldots,N\}$ to itself such that $\sigma(i)\neq \sigma(j)$ for any $1\leq i,j\leq N$, $i\neq j$. Use $\bZ_N^{\sigma}$ to denote the permuted samples: $\bZ_N^{\sigma}=(Z_{\sigma(1)},\ldots,Z_{\sigma(N)})$. Use $\bm{\Sigma}$ to denote the collection of all permutations of $\{1,2,\ldots,N\}$. Then for any test statistic $T$, the permutation test rejects $H_0:\PP=\QQ$ if and only if $|\bm{\Sigma}|^{-1}\sum_{\sigma\in\bm{\Sigma}}\mathds{1}\left\{T(\bZ_N^{\sigma})\geq T(\bZ_N) \right\}\leq \alpha$. In practice, however, performing such permutation test may require very extensive computation, and it is common practice to resort to the Monte Carlo approximation. Specifically, let $\pi_N$ denote the uniform distribution on $\bm{\Sigma}$ and suppose $\sigma^{(1)},\ldots,\sigma^{(R)}$ are $R$ independent samples from $\pi_N$. Then the test with Monte Carlo approximation rejects $H_0$ if and only if 
\begin{align}\label{rection_rule1}
	\tilde{p}:=\frac{1}{R+1}\left(\sum\nolimits_{r=1}^R\mathds{1}\left\{T\left(\bZ_N^{\sigma^{(r)}}\right)\geq T(\bZ_N) \right\}+1\right)\leq \alpha,
\end{align}
or equivalently, $T(\bZ_N)>\hat{q}_{1-\alpha}$. Here $\hat{q}_{1-\alpha}$ denotes the $1-\alpha$ quantile of the test statistic based on the original sample and the $R$ permuted samples, \ie,
\[
\hat{q}_{1-\alpha}:=\inf\left\{u\in\mathbb{R}:\frac{1}{R+1}\left[\sum\nolimits_{r=1}^{R}\mathds{1}\left\{T\left(\bZ_N^{\sigma^{(r)}}\right)\leq u\right\}+\mathds{1}\left\{T\left(\bZ_N\right)\leq u\right\}\right]\geq 1-\alpha\right\}.
\] 
\begin{lemma}\label{lem:rej_rule_equi}
	The following two rejection rules are equivalent:
	$\tilde{p}\leq \alpha\ \Longleftrightarrow\ 
	T(\bZ_N)>\hat{q}_{1-\alpha}$.
\end{lemma}
The next theorem ensures that any test based on the above rejection rules must be an $\alpha$-level test.  See \citet{hoeffding1952large,romano2005exact} for more details.

\begin{theorem}\label{thm:type_one_error}
	Under the null hypothesis $H_0:\PP=\QQ$, for any $\alpha\in(0,1)$ and any test statistic $T=T(\bZ_N)$, the test that rejects $H_0$ if and only if (\ref{rection_rule1}) holds is an $\alpha$-level test. 
\end{theorem}

Based on Theorem \ref{thm:type_one_error}, it immediately follows that the $\widehat{\eta_{\lambda}^2}$ based test that rejects $H_0$ if and only if $\widehat{\eta_{\lambda}^2}>\hat{q}_{1-\alpha}$ with $\hat{q}_{1-\alpha}$ defined accordingly is an $\alpha$-level test. For the $\widehat{\eA^2}$ based test, the result does not follow directly as the test statistic is not a deterministic function of $\bZ_N$. But it suffices to condition on $\bW_L$ first, under which the test statistic is a fixed function of $\bZ_N$, and integrate $\bW_L$ out. 

A natural question to ask is how large $R$ has to be to ensure that the approximation accuracy is not sacrificed too much by using the Monte Carlo approach. The following lemma presents one condition.

\noindent\textbf{Condition I}: for $\alpha,\delta\in(0,1)$,
\begin{align*}
R\geq \alpha^{-2} \left[4\alpha(1-\alpha)+2\log\left(\frac{2}{\delta}\right)\right].
\end{align*}
\begin{lemma}\label{lem:monte_carlo_quantile}
	For any $\alpha,\delta\in(0,1)$, suppose Condition I is satisfied. Then with probability at least $1-\delta$, $\hat{q}_{1-\alpha}\leq F^{-1}\left(1-\frac{\alpha}{2}\right)$.
	Here $F^{-1}(\cdot)$ is the quantile function of $T(\bZ_N^{\sigma})$ with $\sigma\sim \pi_N$ given $\bZ_N$. 
\end{lemma}
As Lemma \ref{lem:monte_carlo_quantile} indicates, under Condition I,
$$
P\left(T(\bZ_N)>\hat{q}_{1-\alpha}\right)\geq P\left(T(\bZ_N)>F^{-1}\left(1-\frac{\alpha}{2}\right)\right)-\delta,
$$
which controls the impact of Monte Carlo approximation on type II error rate.

\section{Minimax Optimality of Single Kernel Tests}
For any positive definite kernel $K$, let $U_{n,m}$ be defined as in Section \ref{sec:MMD}. 
The test statistic based on the permuted sample and the Monte Carlo quantile are defined accordingly as in Section \ref{sec:permutation}.

The next lemma presents a sufficient condition in terms of maximum mean discrepancy that controls the type II error rate. Throughout the rest of this paper, we shall assume the sample sizes from the two populations are balanced up to a constant, \eg, $1\leq m/n\leq r\  \text{for some}\ r\geq 1$. For notation-wise simplicity, use $\tilde{N}$ to denote $(1/n+1/m)^{-1}$ and 
$n,m,N,\tilde{N}$ are all in the same order.

\begin{lemma}\label{lem:sk_general}
	For any $\alpha,\delta\in(0,1)$, assume that Condition I is satisfied. Then there exists a positive constant $C=C(r,\alpha,\delta)$ such that 
	\begin{align}\label{cond:sk_general}
		\MMD^2(\PP,\QQ)\geq C\tilde{N}^{-1}\sqrt{\lambda_{\max}(C_K)\left\|K\right\|_{\infty}\max\{\|p\|_{L_2(\rho)}^2,\|q\|_{L_2(\rho)}^2\}},
	\end{align}
	suffices to ensure $P\left(U_{n,m}>\hat{q}_{1-\alpha}\right)\geq 1-3\delta$.
\end{lemma}

\subsection{Moderated MMD}
Recall that $\widehat{\eta_{\lambda}^2}$ is a special case of $U_{n,m}$ with $K=K_{\lambda}$. 
As Lemma \ref{lem:sk_general} suggests, if the rejection criterion of the two-sample test is $\widehat{\eta_{\lambda}^2}>\hat{q}_{1-\alpha}$, two important factors for controlling the type II error rate are $\lambda_{\max}(C_{K_{\lambda}})$ and $\|K_{\lambda}\|_{\infty}$. The latter one is the so-called maximal marginal degrees of freedom. While $\lambda_{\max}(C_{K_{\lambda}})$ can be bounded as Lemma \ref{lem:newRKHS} indicates: $
\lambda_{\max}(C_{K_{\lambda}})=\lambda_{\max}[(C_K+\lambda\IH)^{-1}C_K]\leq 1$,
we need to make an important assumption about $\|K_{\lambda}\|_{\infty}$. We assume that $\|K_{\lambda}\|_{\infty}\lesssim \Ncal(\lambda)$ for $\lambda>0$. Note that the effective dimension
$
\Ncal(\lambda)=\tr[(C_K+\lambda\IH)^{-1}C_K]=\EE K_{\lambda}(W,W)\leq \sup_{x\in\Xcal}K_{\lambda}(x,x)=\|K_{\lambda}\|_{\infty}$.
Hence our assumption indeed means $\|K_{\lambda}\|_{\infty}$ and $\Ncal(\lambda)$ are of the same order. Since
$
\Ncal(\lambda)=\sum_{k}\frac{\lambda_k}{\lambda_k+\lambda}\asymp \lambda^{-\frac{1}{2s}},
$
the assumption can be presented formally as $
\|K_{\lambda}\|_{\infty}\leq M_1\lambda^{-\frac{1}{2s}}$
for some $M_1>0$. Under this assumption, the $\widehat{\eta_{\lambda}^2}$-based two-sample test with properly chosen $\lambda$ and sufficiently large $R$ is guaranteed to be minimax optimal. 
\begin{theorem}\label{thm:single0_us}
	Let $M_0^{-1}\tilde{N}^{-\frac{4s(\theta+1)}{4s+\theta+1}}\leq \lambda \leq M_0\tilde{N}^{-\frac{4s(\theta+1)}{4s+\theta+1}}$
	for some $M_0\geq 1$. For any $\alpha,\beta\in(0,1)$, suppose Condition I is satisfied with $\alpha$ and $\delta=\beta/3$. Then there exists a positive constant $C(M,M_0,M_1,r,\alpha,\beta)$ such that \[
	\Delta(\theta)\geq C(M,M_0,M_1,r,\alpha,\beta)\tilde{N}^{-\frac{2s}{4s+\theta+1}},
	\]
	suffices to ensure that $\inf_{(\PP,\QQ)\in\Pcal(\Delta(\theta),\theta,M)}P\left(\widehat{\eta_{\lambda}^2}>\hat{q}_{1-\alpha}\right)\geq 1-\beta$.
\end{theorem}

\begin{corollary}\label{cor:single_cr0}
	Let $\lambda_N\asymp \tilde{N}^{-\frac{4s(\theta+1)}{4s+\theta+1}}$. Suppose that $R_N\rightarrow \infty$. Then for any $\alpha\in(0,1)$, 
	$\Delta_N(\theta)\left/\tilde{N}^{-\frac{2s}{4s+\theta+1}}\right.\rightarrow \infty$
	suffices to ensure that $\inf_{(\PP,\QQ)\in\Pcal(\Delta_N(\theta),\theta,M)}P\left(\widehat{\eta_{\lambda}^2}>\hat{q}_{1-\alpha}\right)\rightarrow 1$.
	
\end{corollary}

\subsection{Empirical Moderated MMD}
Let $
\tilde{\Delta}(\lambda):=\left((C_K+\lambda\IH)^{-\frac{1}{2}}(\widehat{C}_K-C_K)(C_K+\lambda\IH)^{-\frac{1}{2}}+\IH\right)^{-1}-\IH$
so that 
\[
(\widehat{C}_K+\lambda\IH)^{-1}=(C_K+\lambda\IH)^{-\frac{1}{2}}\left(\IH+\tilde{\Delta}(\lambda)\right)(C_K+\lambda\IH)^{-\frac{1}{2}},
\]
and therefore
\begin{align}\label{ineq:empirical}
	(1-\|\tilde{\Delta}(\lambda)\|_{op})(C_K+\lambda\IH)^{-1}\preceq(\widehat{C}_K+\lambda\IH)^{-1}\preceq (1+\|\tilde{\Delta}(\lambda)\|_{op})(C_K+\lambda\IH)^{-1}.
\end{align}
Here, for two self-adjoint operators $A$ and $B$, we write $A\preceq B$ or $B\succeq A$ if $B-A$ is positive semidefinite and $\|A\|_{op}$ denotes the operator norm of $A$.

The following lemma presents a probabilistic bound of 
$\|\tilde{\Delta}(\lambda)\|_{op}$. When $\|\tilde{\Delta}(\lambda)\|_{op}$ is bounded by a sufficiently small constant, $(\widehat{C}_K+\lambda\IH)^{-1}$ and $(C_K+\lambda\IH)^{-1}$ are of the same order in the sense of (\ref{ineq:empirical}). This property is the key factor that guarantees the optimality of the $\widehat{\eA^2}$ based test.

\begin{lemma}\label{lem:empirical_op}
	For any $\delta>0$ and any $\epsilon>0$, there exists $C(\epsilon)>0$ such that if \[
	L(\lambda)\geq C(\epsilon)\|K_{\lambda}\|_{\infty}\cdot \log\left(\frac{\lambda_{\max}(C_K)+\lambda}{\lambda_{\max}(C_K)}\cdot\frac{C\Ncal(\lambda)}{\delta}\right),
	\] 
	where  $\Ncal(\lambda)=\tr\left[(C_K+\lambda\IH)^{-1}C_K\right]$, 
	then $P(\|\widetilde{\Delta}(\lambda)\|_{op}<\epsilon)\geq 1-\delta$. Therefore, for a sequence of $\lambda_N>0$, $L_N/ [\|K_{\lambda_N}\|_{\infty}\max\{\log(\Ncal(\lambda_N)),1\}]\rightarrow \infty$ suffices to ensure that $\left\|\widetilde{\Delta}(\lambda_N)\right\|_{op}\stackrel{p}{\rightarrow} 0$.
\end{lemma}

\noindent{\bf Condition II}: for $\delta\in(0,1)$,
$
L(\lambda)\geq C\left(1/3\right)\|K_{\lambda}\|_{\infty}\cdot \log\left(\frac{\lambda_{\max}(C_K)+\lambda}{\lambda_{\max}(C_K)}\cdot\frac{C\Ncal(\lambda)}{\delta}\right)
$
with $C(1/3)$ specified as in Lemma \ref{lem:empirical_op}.

Now we are ready to present the main theorem of this paper.
\begin{theorem}\label{thm:single_us}
	Let $M_0^{-1}\tilde{N}^{-1\frac{4s(\theta+1)}{4s+\theta+1}}\leq\lambda \leq M_0 \tilde{N}^{-\frac{4s(\theta+1)}{4s+\theta+1}}$
	for some $M_0\geq 1$. For any $\alpha,\beta\in(0,1)$, suppose that Condition I and Condition II are satisfied with $\alpha$ and $\delta=\beta/4$.
	Then there exists a positive constant $C(M,M_0,M_1,r,\alpha,\beta)$ such that
	\[
	\Delta(\theta)\geq C(M,M_0,M_1,r,\alpha,\beta)\tilde{N}^{-\frac{2s}{4s+\theta+1}},
	\]
	suffices to ensure that $
	\inf_{(\PP,\QQ)\in\Pcal(\Delta(\theta),\theta,M)}P\left(\widehat{\eA^2}>\hat{q}_{1-\alpha}\right)\geq 1-\beta$.
	
\end{theorem}

\begin{corollary}\label{cor:single_cr}
	Let $\lambda_N\asymp \tilde{N}^{-\frac{4s(\theta+1)}{4s+\theta+1}}$. Suppose that $R_N\rightarrow \infty$ and $L_N/[ \lambda_N^{-\frac{1}{2s}}\log(\lambda_N^{-1})]\rightarrow \infty$. Then for any $\alpha\in(0,1)$, $\Delta_N(\theta)\left/\tilde{N}^{-\frac{2s}{4s+\theta+1}}\right.\rightarrow \infty$
	suffices to ensure that
	$$
	\inf_{(\PP,\QQ)\in\Pcal(\Delta_N(\theta),\theta,M)}P\left(\widehat{\eA^2}>\hat{q}_{1-\alpha}\right)\rightarrow 1.
	$$
	
\end{corollary}

\subsection{Lower Bound Result}
In order to verify the minimax optimality of the tests constructed in Theorem \ref{thm:single0_us} and Theorem \ref{thm:single_us}, we show that no other $\alpha$-level test can attain a detection boundary with smaller order. Recall the definition of minimum detection boundary in Section \ref{sec:minimax_two_sample_test}.
\begin{theorem}\label{thm:lower_bound}
	For the two-sample test problem (\ref{formulation:two_sample_test}), and for any $\alpha,\beta\in (0,1)$, there exists a positive constant $C(M,M_1,r,\alpha,\beta)$ such that $\Delta_{\min}(\alpha,\beta)\geq C(M,M_1,r,\alpha,\beta)\tilde{N}^{-2s/(4s+\theta+1)}$.
\end{theorem}

Theorem \ref{thm:lower_bound} combined with Theorems \ref{thm:single0_us} and \ref{thm:single_us} ensures that the minimum detection boundary of (\ref{formulation:two_sample_test}) is exactly of the order $\tilde{N}^{-2s/(4s+\theta+1)}$. And the minimax optimality of $\widehat{\eta_{\lambda}^2}$ and $\widehat{\eA^2}$ based tests is proved accordingly.

\section{Adaptation}
Note that to achieve minimax optimality of the tests considered in Theorem \ref{thm:single0_us} and Theorem \ref{thm:single_us}, $\lambda$ needs to be chosen carefully. In particular, $\lambda\asymp \tilde{N}^{-\frac{4s(\theta+1)}{4s+\theta+1}}$. In practice, however, it is hard to know \ap\ which regularity parameter $\theta$ should be considered for the alternative hypothesis. A general approach to address this issue is through adaptation. We shall consider a list of moderation parameters and let the most appropriate one be selected through optimization. Specifically, let $H=\inf\{h\in\mathbb{N}:2^{-h}\leq (1/n+1/m)^{4s}\}$ and $\Lambda=\{2^{-h}:h\in\mathbb{N},\ 0\leq h\leq H\}$. Namely, $\Lambda$ is a geometric sequence such that $\max\Lambda=1$ and $\min\Lambda\asymp (1/n+1/m)^{4s}$. Construct the adaptive test statistic as $\tilde{T}:=\tilde{N}\sup\nolimits_{\lambda\in\Lambda}\widehat{\eA^2}(\lambda)/\widehat{s_{\mathrm{App}}}(\lambda)$. We write $\lambda$ explicitly to emphasize its dependence. Then $2\tilde{N}^{-2} \widehat{s_{\mathrm{App}}}^2(\lambda)$ is a consistent estimator of $\var[\widehat{\eA^2}(\lambda)|\bW_L]$ under $H_0$, where
\begin{align*}
	\widehat{s_{\mathrm{App}}}^2(\lambda)=&\frac{1}{N(N-1)}\sum\limits_{1\leq i\neq j\leq N}\KA^2(Z_i,Z_j)-\frac{2}{N}\sum\limits_{i=1}^N\left[\frac{1}{N-1}\sum\limits_{j\neq i}\KA(Z_i,Z_j)\right]^2\\&+\left[\frac{1}{N(N-1)}\sum\limits_{1\leq i\neq j\leq N}\KA(Z_i,Z_j)\right]^2.
\end{align*}
This type of adaptive approach through optimization over a collection of single test statistics has been commonly considered in the literature on minimax nonparametric tests \citep{ingster2000adaptive} and MMD-based adaptive tests have been proposed following this spirit \citep{balasubramanian2021optimality,li2024optimality}. The loss in terms of detection boundary by doing adaptation is only of the order $\log\log \tilde{N}$ to certain power. Although we only consider adaptive test based on empirical moderated MMD, the one based on moderated MMD can be proposed in a similar way and has similar property as in the following theorem. 

\begin{theorem}\label{thm:adapt_us}
	For any $\alpha,\beta\in (0,1)$, suppose that Condition I and Condition II are satisfied with $\alpha$ and $\delta=\beta/4$ for every $\lambda\in\Lambda$. Then there exists a positive constant $C(s,M,M_1,r,\alpha,\beta)$ such that
	\[
	\Delta(\theta)\geq C(s,M,M_1,r,\alpha,\beta)\left(\tilde{N}^{-1}\log\log \tilde{N}\right)^{\frac{2s}{4s+\theta+1}},
	\]
	suffices to ensure that $
	\inf_{(\PP,\QQ)\in\Pcal(\Delta(\theta),\theta,M)}P\left(\tilde{T}>\hat{q}_{1-\alpha}\right)\geq 1-\beta$.
\end{theorem}

\begin{corollary}\label{cor:adapt_cr}
	Suppose $R_N\rightarrow \infty$ and $\inf_{\lambda\in\Lambda_N}L_N(\lambda)/[ \lambda^{-\frac{1}{2s}}\log(\lambda^{-1})]\rightarrow \infty$.
	For any $\alpha\in(0,1)$, there exists a positive constant $C(M,M_1,r)$ such that if 
	\[
	\Delta_N(\theta)\geq C\left(\tilde{N}^{-1}\log\log \tilde{N}\right)^{\frac{2s}{4s+\theta+1}},
	\]
	then $\inf_{(\PP,\QQ)\in\Pcal(\Delta_N(\theta),\theta,M)}P\left(\tilde{T}>\hat{q}_{1-\alpha}\right)\rightarrow 1$.
	
\end{corollary}

\section{Numerical Experiments}
Consider the following setting. Let $\Xcal=[0,1]$ and the RKHS on $\Xcal$ with the reproducing kernel $K(x,x')=1+\frac{(-1)^{s-1}}{(2s)!}B_{2s}((x-x')-\lfloor x-x'\rfloor)$, where $B_{2s}$ is the $2s$-Bernoulli polynomial. Let $\rho$ be the uniform distribution on $\Xcal$. Then eigenfunctions and eigenvalues of $K$ (with respect to $\rho$) are $1,\ \ldots,\ \sqrt{2}\cos(2\pi k x),\ \sqrt{2}\sin(2\pi k x),\ \ldots$ and $1,\ \ldots,\ (2\pi k)^{-2s},\ (2\pi k)^{-2s},\ \ldots$ respectively. See \citet{wahba1990spline} for more details. Consider the two-sample test where
$
p(x)=1+\sqrt{2}\delta\sin(2\pi k x),\ q(x)=1$ with $\delta$ and $k$ to be specified later. Let $s=1$. Let $n=m=200$ and $\delta=3n^{-1/3}\approx 0.51$, $k=\lfloor n^{1/3}\rfloor=5$. 
Set $R=500$ 
and repeat such experiment $100$ times to estimate the power.

\subsection{Part I}
 In this part, with a properly chosen $L$, we illustrate how the performance of $\eA^2$ based test changes as $\lambda$ decreases. We consider two fixed $L$s, where $L_1=n=200$ and $L_2=N=400$. For each fixed $L$, consider a geometric sequence of $\lambda$, $\{2^{-a}\}_{0\leq a\leq 14}$. The observed power ($\pm$ one standard error) is then plotted against the choice of $\lambda$. For comparison, also consider the test based on the truncated kernel as proposed in \citet{balasubramanian2021optimality}. Let $K_{\mathrm{Truc}}$ be constructed by the first $2K_{\mathrm{end}}+1$ pairs of the eigenvalues and the eigenfunctions of $K$ which are computed theoretically instead of being estimated: $
K_{\mathrm{Truc}}(x,x')=1+\sum\nolimits_{k=1}^{K_{\mathrm{end}}}[1+\lambda(2\pi k)^{2s}]^{-1}2\cos[2\pi k(x-x'))]$.
Consider two fixed $K_{\mathrm{end}}$s where $K_1=k=5$ and $K_2=2k=10$, and the same sequence of $\lambda$ used above.

For both tests, the importance of the tuning parameter $\lambda$ is illustrated clearly via the plot. As $\lambda$ decreases, the power of $\TApp$ gradually increases, attains its maximum at $\lambda=2^{-10}\approx 10^{-3}$ and then drops down, while the curve for the test associated with $K_{\mathrm{Truc}}$ first increases and then stays flat. As expected, an excessively shrinking $\lambda$ makes the variance of the test statistic too large, which then weakens the power of the test. That issue is less severe for $K_{\mathrm{Truc}}$ due to the control by $K_{\mathrm{end}}$. 

Both tests attain high power with properly chosen $\lambda$. As a comparison, the power for the MMD-based test, which uses the original kernel $K$ is 0.09 and that for the test which uses Gaussian kernel and the median heuristic for determining the scaling parameter is 0.11.

\subsection{Part II}
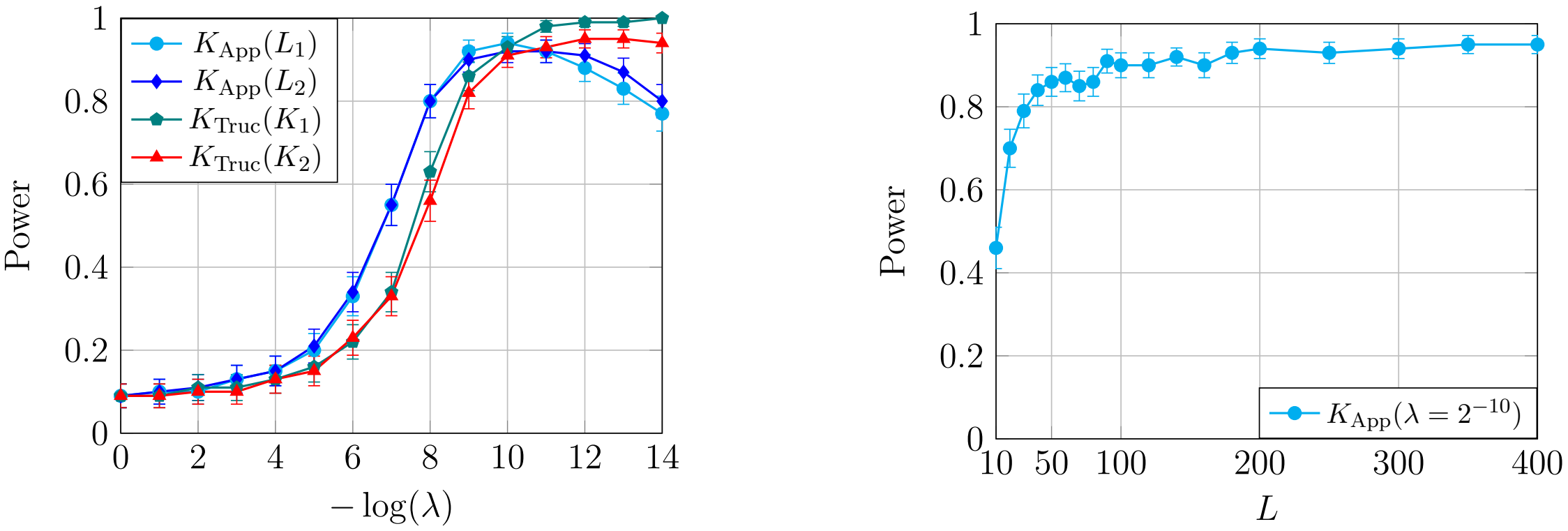
\begin{figure*}[!htbp]
	\begin{minipage}{0.5\textwidth}
		\centering
		\begin{tikzpicture}[scale=0.8]
			\begin{axis}[
				height=6.5cm,
				width=8cm,
				grid=major,
				xlabel = $-\log(\lambda)$,
				ylabel=Power,
				xmax = 14,
				xmin = 0,
				ymax = 1,
				ymin = 0,
				xtick={0,2,4,6,8,10,12,14},
				legend style={at={(0,1)},anchor=north west, font=\small,nodes={scale=0.915, transform shape}
				}
				]
				\addplot[line width=0.75pt,mark=*,cyan,error bars/.cd,
				y dir=both,y explicit]
				coordinates {
					(0,0.09)+-(0,0.0286)
					(1,0.1)+-(0,0.03)
					(2,0.1)+-(0,0.03)
					(3,0.13)+-(0,0.0336)
					(4,0.15)+-(0,0.0357)
					(5,0.2)+-(0,0.04)
					(6,0.33)+-(0,0.047)
					(7,0.55)+-(0,0.0497)
					(8,0.8)+-(0,0.04)
					(9,0.92)+-(0,0.0271)
					(10,0.94)+-(0,0.0237)
					(11,0.92)+-(0,0.0271)
					(12,0.88)+-(0,0.0325)
					(13,0.83)+-(0,0.0376)
					(14,0.77)+-(0,0.0421)
				};  \addlegendentry{$\KA$($L_1$)} ;
				\addplot[line width=0.75pt,mark=diamond*,blue,error bars/.cd,
				y dir=both,y explicit]
				coordinates {
					(0,0.09)+-(0,0.0286)
					(1,0.1)+-(0,0.03)
					(2,0.11)+-(0,0.0313)
					(3,0.13)+-(0,0.0336)
					(4,0.15)+-(0,0.0357)
					(5,0.21)+-(0,0.0407)
					(6,0.34)+-(0,0.0474)
					(7,0.55)+-(0,0.0497)
					(8,0.8)+-(0,0.04)
					(9,0.9)+-(0,0.03)
					(10,0.92)+-(0,0.0271)
					(11,0.92)+-(0,0.0271)
					(12,0.91)+-(0,0.0286)
					(13,0.87)+-(0,0.0336)
					(14,0.8)+-(0,0.04)
				};  \addlegendentry{$\KA$($L_2)$} ;
				\addplot[line width=0.75pt,mark=pentagon*,teal,error bars/.cd,
				y dir=both,y explicit]
				coordinates {
					(0,0.09)+-(0,0.0286)
					(1,0.09)+-(0,0.0286)
					(2,0.11)+-(0,0.0313)
					(3,0.11)+-(0,0.0313)
					(4,0.13)+-(0,0.0336)
					(5,0.16)+-(0,0.0367)
					(6,0.22)+-(0,0.0414)
					(7,0.34)+-(0,0.0474)
					(8,0.63)+-(0,0.0483)
					(9,0.86)+-(0,0.0347)
					(10,0.93)+-(0,0.0255)
					(11,0.98)+-(0,0.014)
					(12,0.99)+-(0,0.0099)
					(13,0.99)+-(0,0.0099)
					(14,1)+-(0,0)
				};  \addlegendentry{$K_{\mathrm{Truc}}$($K_1)$} ;
				\addplot[line width=0.75pt,mark=triangle*,red,error bars/.cd,
				y dir=both,y explicit]
				coordinates {
					(0,0.09)+-(0,0.0286)
					(1,0.09)+-(0,0.0286)
					(2,0.1)+-(0,0.03)
					(3,0.1)+-(0,0.03)
					(4,0.13)+-(0,0.0336)
					(5,0.15)+-(0,0.0357)
					(6,0.23)+-(0,0.0421)
					(7,0.33)+-(0,0.047)
					(8,0.56)+-(0,0.0496)
					(9,0.82)+-(0,0.0384)
					(10,0.91)+-(0,0.0286)
					(11,0.93)+-(0,0.0255)
					(12,0.95)+-(0,0.0218)
					(13,0.95)+-(0,0.0218)
					(14,0.94)+-(0,0.0237)
				};  \addlegendentry{$K_{\mathrm{Truc}}$($K_2)$} ;
			\end{axis}
		\end{tikzpicture}
	\end{minipage}
	\begin{minipage}{0.5\textwidth}
		\centering
		\begin{tikzpicture}[scale=0.8]
			\begin{axis}[
				height=6.5cm,
				width=8cm,
				grid=major,
				xlabel = $L$,
				ylabel=Power,
				xmax = 400,
				xmin = 10,
				ymax = 1,
				ymin = 0,
				xtick={10,50,100,200,300,400},
				legend style={at={(1,0)},anchor=south east, font=\small,nodes={scale=0.87, transform shape}
				}
				]
				\addplot[line width=0.75pt,mark=*,cyan,error bars/.cd,
				y dir=both,y explicit]
				coordinates {
					(10,0.46)+-(0,0.0498)
					(20,0.7)+-(0,0.0458)
					(30,0.79)+-(0,0.0407)
					(40,0.84)+-(0,0.0367)
					(50,0.86)+-(0,0.0347)
					(60,0.87)+-(0,0.0336)
					(70,0.85)+-(0,0.0357)
					(80,0.86)+-(0,0.0347)
					(90,0.91)+-(0,0.0286)
					(100,0.9)+-(0,0.03)
					(120,0.9)+-(0,0.03)
					(140,0.92)+-(0,0.0218)
					(160,0.9)+-(0,0.03)
					(180,0.93)+-(0,0.0255)
					(200,0.94)+-(0,0.0237)
					(250,0.93)+-(0,0.0255)
					(300,0.94)+-(0,0.0237)
					(350,0.95)+-(0,0.0218)
					(400,0.95)+-(0,0.0218)
				};  \addlegendentry{$\KA$($\lambda=2^{-10}$)} ;
			\end{axis}
		\end{tikzpicture}
	\end{minipage}
	\caption{Observed power against  $\lambda$ (Part I, left) and against $L$ (Part II, right).}\label{fig:power}
\end{figure*}

In this part, we fix $\lambda$ and plot the observed power of $\eA^2$ based test against the choice of $L$. Choose $\lambda=2^{-10}$ and let the choice of $L$ range from $10$ to $400$. It can be observed from the plot that the power of the test is above $90\%$ for $L\geq 100$ and above $93\%$ for $L\geq 200$ (Figure~\ref{fig:power}).

\section{Concluding Remarks}
In this paper, we investigate the statistical characteristics of the moderated MMD-based two-sample test. In particular, we link its characteristics with the so-called maximal marginal degrees of freedom of the reproducing kernel. The maximal marginal degrees of freedom not only tells whether the moderated MMD-based two-sample test is minimax optimal, but it also determines the size of the empirical moderated kernel such that the empirical moderated MMD test is also minimax optimal. Similar results hold for the adaptive tests as well. Moreover, all these theoretical properties are proved for the permutation tests, which are how the MMD and empirical MMD-based tests are actually implemented in practice. 

In practice, most times, the exact expression of the moderated kernel is hard to derive, and a natural idea is to use the empirical moderated kernel to approximate it. However, whether the minimax optimality can still be maintained by the empirical moderated MMD based test was still unclear, which was exactly the open question in \citet{balasubramanian2021optimality} that remained to be answered. Our paper has answered that question and thus bridged the gap between the tests for which we proved the theoretical properties and the tests that we implemented in practice. 

\section{Proofs}
\subsection{Proofs of Main Theoretical Results}
Throughout the proofs, we write $A\lesssim B$ if there exists a positive constant $C$ such that $A\leq CB$. Generally, we use $C$ to denote positive constants in all the proofs, but they are not necessarily the same.

\begin{proof}[Proof of Lemma \ref{lem:newRKHS}]
	(i) We prove that $\Hcal(K)$ associated with $\langle \cdot,\cdot\rangle$ defined in this lemma is an RKHS whose reproducing kernel is $K_{\lambda}$ in the following steps.
	
	First, note that
	$$
	0=\left\langle f,(C_K+\lambda\IH)f\right\rangle_K\geq \lambda \|f\|_K^2\Longrightarrow f=0.
	$$
	Hence $\langle\cdot,\cdot\rangle$ is a valid inner product.
	
	Second, the two metrics induced by $\langle\cdot,\cdot\rangle$ and $\langle\cdot,\cdot\rangle_K$ are equivalent in the following sense:
	$$
	\lambda\|f\|_K^2\leq \|f\|^2\leq (\lambda_{\max}(C_K)+\lambda)\|f\|_K^2.
	$$
	Hence $(\Hcal(K),\langle\cdot,\cdot\rangle)$ is a Hilbert space.
	
	Thirdly, for any $f\in\Hcal(K)$,
	$$
	f(x)=\langle f,K_x\rangle\leq \left\langle f,(C_K+\lambda\IH)f\right\rangle_K\cdot \left\langle K_x,(C_K+\lambda\IH)^{-1}K_x\right\rangle_K\leq \lambda^{-1}K(x,x)\|f\|^2.
	$$
	So every point evaluation functional is bounded and $(\Hcal(K),\langle\cdot,\cdot\rangle)$ is an RKHS.
	
	Last, for any $x\in\Xcal$, let $K_{\lambda}(x)$ be the Riesz representer of the point evaluation functional $\delta_x$ in $(\Hcal(K),\langle\cdot,\cdot\rangle)$. Then the reproducing kernel is
	\begin{align*}
		\langle K_{\lambda}(x),K_{\lambda}(x')\rangle = \delta_x\left[K_{\lambda}(x')\right]=\langle K_{\lambda}(x'),K_x\rangle_K=&\left\langle K_{\lambda}(x'),(C_K+\lambda\IH)^{-1}K_x\right\rangle\\
		=&\delta_{x'}\left[(C_K+\lambda\IH)^{-1}K_x\right]=K_{\lambda}(x,x'). 
	\end{align*}
	
	The Moore-Aronszajn Theorem ensures the uniqueness of RKHS whose reproducing kernel is $K_{\lambda}$.
	
	(ii) We prove the remaining statements of this lemma. Point 1 has  been proved as above.
	
	Recall that $T$ is defined as the identity mapping from $\Hcal(K_{\lambda})$ to $\Hcal(K)$. Let $T^*$ be the adjoint operator of $T$. Based on Point 1, for any $f\in\Hcal(K_{\lambda})$, $f'\in\Hcal(K)$,
	$$
	\langle Tf,f'\rangle_K =\left\langle f,T^{-1}(C_K+\lambda\IH)^{-1}f'\right\rangle_{K_{\lambda}}. 
	$$
	Therefore, $T^*=T^{-1}(C_K+\lambda\IH)^{-1}$. 
	
	Then for $x\in\Xcal$,
	$$
	\delta_x[f]=\langle Tf,K_x\rangle_K =\langle f,T^*K_x\rangle_{K_{\lambda}},\ \forall f\in\Hcal(K_{\lambda}).
	$$
	Hence the canonical feature map of $x$ in $\Hcal(K_{\lambda})$ is $$K_{x}(\lambda)=T^*K_x=T^{-1}(C_K+\lambda\IH)^{-1}K_x.$$ 
	
	Similarly, observe that for a probability distribution $\PP$, 
	$$
	\EE_{\PP}f(X)=\langle Tf,\mu_{\PP}\rangle_K=\langle f,T^*\mu_{\PP}\rangle_{K_{\lambda}},\ \forall f\in\Hcal(K_{\lambda}),
	$$
	which indicates that the kernel embedding of $\PP$ in $\Hcal(K_{\lambda})$ is $$\tilde{\mu}_{\PP}=T^*\mu_{\PP}=T^{-1}(C_K+\lambda\IH)^{-1}\mu_{\PP}.$$
	
	Last, for any $f,g\in\Hcal(K_{\lambda})$,
	$$
	\int_{x\in\Xcal}f(x)g(x)d\rho(x)=\langle Tf,C_KTg\rangle_K=\langle f, T^*C_KTg\rangle_{K_{\lambda}},  
	$$
	from which it follows that the covariance operator on $\Hcal(K_{\lambda})$ is 
	$$
	C_{K_{\lambda}}=T^*C_KT=T^{-1}(C_K+\lambda\IH)^{-1}C_KT.
	$$
\end{proof}

\begin{proof}[Proof of Lemma \ref{lem:exact_exp_KA}]
	Let $S_W$ be the linear operator from $\RR^L$ to $\Hcal(K)$ such that
	$$
	S_W\bm{\alpha}=\frac{1}{\sqrt{L}}\sum\limits_{l=1}^L\alpha_lK_{W_l},\quad\forall\bm{\alpha}=(\alpha_1,\ldots,\alpha_L)^{\mathsf{T}} \in \RR^L.
	$$
	Then the adjoint operator of $S_W$ is $S_W^*$ from $\Hcal(K)$ to $\RR^L$ such that
	$$
	S_W^*f=\frac{1}{\sqrt{L}}\left(\langle K_{W_1},f\rangle,\ldots,\langle K_{W_L},f\rangle\right)^{\mathsf{T}}=\frac{1}{\sqrt{L}}\left(f(W_1),\ldots,f(W_L)\right)^{\mathsf{T}},\quad\forall\ f\in\Hcal(K),
	$$
	and it immediately follows that
	$$
	S_WS_W^*=\hat{C}_K,\qquad S_W^*S_W=L^{-1}K(\bW_L,\bW_L).
	$$

	Note that
	$$
	\left(\hat{C}_K+\lambda\IH\right)^{-1}=\lambda^{-1}\IH-\lambda^{-1}\left(\hat{C}_K+\lambda\IH\right)^{-1}\hat{C}_K.
	$$
	And
	\begin{align*}
		\left(\hat{C}_K+\lambda\IH\right)^{-1}\hat{C}_K
		=(S_WS_W^*+\lambda\IH)^{-1}S_WS_W^*=&S_W(S_W^*S_W+\lambda I)^{-1}S_W^*\\=&S_W(L^{-1}K(\bW_L,\bW_L)+\lambda I)^{-1}S_W^*,
	\end{align*}
	considering that $$
	(S_WS_W^*+\lambda\IH)^{-1}S_W=S_W(S_W^*S_W+\lambda I)^{-1}.
	$$
	Here $I$ is the identity matrix. Therefore,
	$$
	\KA(x,x')=\lambda^{-1}K(x,x')-\lambda^{-1}L^{-1}K(x',\bW_L)(L^{-1}K(\bW_L,\bW_L)+\lambda I)^{-1}K(\bW_L,x).
	$$
\end{proof}

\begin{proof}[Proof of Lemma \ref{lem:rej_rule_equi}]
	Let $T^{(1)},\ldots,T^{(R+1)}$ be the order statistics of $T\left(\bZ_N^{\sigma^{(1)}}\right)$, $\ldots, T\left(\bZ_N^{\sigma^{(R)}}\right)$, $T(\bZ_N)$. Observe that
	\begin{align*}
		\tilde{p}\leq \alpha\Longleftrightarrow\sum\limits_{r=1}^{R+1}\mathds{1}\left\{T^{(r)}\geq T(\bZ_N)\right\}\leq \lfloor(R+1)\alpha\rfloor
		\Longleftrightarrow T(\bZ_N)>T^{(R+1-\lfloor(R+1)\alpha\rfloor)}.
	\end{align*}	
	On the other hand,
	\begin{align*}
		&\frac{1}{R+1}\left[\sum\limits_{r=1}^{R}\mathds{1}\left\{T\left(\bZ_N^{\sigma^{(r)}}\right)\leq u\right\}+\mathds{1}\left\{T\left(\bZ_N\right)\leq u\right\}\right]\geq 1-\alpha\\
		\Longleftrightarrow&\sum\limits_{r=1}^{R+1}\mathds{1}\left\{T^{(r)}\leq u\right\}\geq \lceil(R+1)(1-\alpha)\rceil\\
		\Longleftrightarrow&u\geq T^{(\lceil(R+1)(1-\alpha)\rceil)}.
	\end{align*}
	Hence $\hat{q}_{1-\alpha}=T^{(\lceil(R+1)(1-\alpha)\rceil)}$. The proof is finished by observing that
	$$
	R+1-\lfloor(R+1)\alpha\rfloor=\lceil(R+1)(1-\alpha)\rceil.
	$$
\end{proof}

\begin{proof}[Proof of Theorem \ref{thm:type_one_error}]
	To prove the result, we shall directly apply (15.8) in \citet{lehmann2005testing}. The following two facts ensure that (15.8) can be readily applied.
	\begin{itemize}
		\item The set of all permutations of $\{1,\ldots,N\}$, $\bm{\Sigma}$, forms a group.
		\item The so-called {\it randomization hypothesis} assumption is satisfied in the sense that $\bZ_N$ and $\bZ_N^{\sigma}$ have the same distribution under $H_0$ for any given permutation $\sigma\in\bm{\Sigma}$.
	\end{itemize}
	Then it immediately follows that $P\left(\tilde{p}\leq \alpha\right)\leq \alpha$.
\end{proof}

\begin{proof}[Proof of Lemma \ref{lem:monte_carlo_quantile}]
	Let 
	$$
	\hat{F}_R(u)=\frac{1}{R}\sum\limits_{r=1}^{R}\mathds{1}\left\{T\left(\bZ_N^{\sigma^{(r)}}\right)\leq u\right\},
	$$
	be the empirical distribution of $T(\bZ_N^{\sigma})$ given $\bZ_N$, and $F(u)$ be the distribution of $T(\bZ_N^{\sigma})$ given $\bZ_N$. The DKW inequality ensures that for any $\epsilon>0$,
	$$
	P\left(\sup\limits_{u\in\RR}\left.\left|\hat{F}_R(u)-F(u)\right|\geq \epsilon\right|\bZ_N\right)\leq 2\exp(-2R\epsilon^2).
	$$
	Let $2\exp(-2R\epsilon^2)=\delta$. Then 
	$$
	\epsilon=\sqrt{\frac{1}{2R}\log\left(\frac{2}{\delta}\right)}.
	$$
	For any given $\bZ_N$, with probability at least $1-\delta$,
	$$
	\hat{F}_R(u)\geq F(u)-\epsilon,\ \forall u.
	$$
	
	Let $\hat{F}_R^{-1}(\cdot)$ and $F^{-1}(\cdot)$ be the inverse cumulative distribution functions of $\hat{F}_R(\cdot)$ and $F(\cdot)$ respectively. Then with probability at least $1-\delta$, for any $a\in(0,1-\epsilon)$,
	$$
	\hat{F}_R\left(F^{-1}(a+\epsilon)\right)\geq F(F^{-1}(a+\epsilon))-\epsilon\geq a,
	$$
	from which it follows that
	$$
	\hat{F}_R^{-1}(a)\leq F^{-1}(a+\epsilon).
	$$
	
	To bound $\hat{q}_{1-\alpha}$, observe that
	\begin{align*}
		\hat{q}_{1-\alpha}=&\inf\left\{u\in\mathbb{R}:\frac{1}{R+1}\left[\sum\limits_{r=1}^{R}\mathds{1}\left\{T\left(\bZ_N^{\sigma^{(r)}}\right)\leq u\right\}+\mathds{1}\left\{T\left(\bZ_N\right)\leq u\right\}\right]\geq 1-\alpha\right\}
		\\\leq &\inf\left\{u\in \RR:\ \frac{1}{R}\sum\limits_{r=1}^{R}\mathds{1}\left\{T\left(\bZ_N^{\sigma^{(r)}}\right)\leq u\right\}\geq \frac{R+1}{R}(1-\alpha)\right\}=\hat{F}_R^{-1}\left(\frac{R+1}{R}(1-\alpha)\right).
	\end{align*}
	Therefore, if $(R+1)/R\cdot(1-\alpha)+\epsilon<1$, then given $\bZ_N$, with probability at least $1-\delta$,
	$$
	\hat{q}_{1-\alpha}\leq F^{-1}\left(\frac{R+1}{R}(1-\alpha)+\epsilon\right).
	$$
	In particular, we can require 
	$$
	\frac{R+1}{R}(1-\alpha)+\epsilon\leq 1-\frac{\alpha}{2}\Longleftrightarrow R\geq \alpha^{-2}\left[\sqrt{2\alpha(1-\alpha)+\frac{1}{2}\log\left(\frac{2}{\delta}\right)}+\sqrt{\frac{1}{2}\log\left(\frac{2}{\delta}\right)}\right]^2,
	$$
	which holds as long as 
	\begin{align*}
		R\geq \alpha^{-2} \left[4\alpha(1-\alpha)+2\log\left(\frac{2}{\delta}\right)\right].
	\end{align*}
	Under this condition, 
	$$
	F^{-1}\left(\frac{R+1}{R}(1-\alpha)+\epsilon\right)\leq F^{-1}\left(1-\frac{\alpha}{2}\right).
	$$
\end{proof}

In the rest of the proofs, we shall use the following two common techniques repeatedly.
\begin{enumerate}
	\item If $A_1\geq 2A_2$ and $A_1\geq 2A_3$, then $A_1\geq A_2+A_3$. Hence 
	$$
	P(A_1\geq A_2+A_3)\geq P(A_1\geq 2A_2,\ A_1\geq 2A_3)\geq P(A_1\geq 2A_2)+P(A_1\geq 2A_3)-1.
	$$
	\item For events $E_1,E_2,E_3$, if given $E_3$, $E_2$ is a sufficient condition of $E_1$, \ie, $E_2\cap E_3\subset E_1\cap E_3$, then 
	$$
	P(E_1)\geq P(E_1\cap E_3)\geq P(E_2\cap E_3)\geq P(E_2)+P(E_3)-1.
	$$
\end{enumerate}

\begin{proof}[Proof of Lemma \ref{lem:sk_general}]
	
	Lemma \ref{lem:tp2} suggests that
	\begin{align*}
		P\left(U_{n,m}>\hat{q}_{1-\alpha}\right)\geq P(\MMD^2(\PP,\QQ)\geq 2\hat{q}_{1-\alpha})-\delta,
	\end{align*}
	if $\MMD^2(\PP,\QQ)\geq 2\sqrt{\delta^{-1}\var(U_{n,m})}$. 
	
	Based on Lemma \ref{lem:var_ctrl}, $\MMD^2(\PP,\QQ)\geq 2\sqrt{\delta^{-1}\var(U_{n,m})}$ as long as
	\begin{align*}
		\MMD^2(\PP,\QQ)\geq C\left(\delta^{-1}+\delta^{-\frac{1}{2}}\right)\sqrt{\left(\frac{1}{n}+\frac{1}{m}\right)^2\lambda_{\max}(C_K)\|K\|_{\infty}\max\left\{\|p\|_{L_2(\rho)}^2,\|q\|_{L_2(\rho)}^2\right\}},
	\end{align*}
	for some sufficiently large positive constant $C$.
	
	Based on Lemma \ref{lem:permutation_bd}, $P(\MMD^2(\PP,\QQ)\geq 2\hat{q}_{1-\alpha})\geq 1-2\delta$ if 
	$$
	\MMD^2(\PP,\QQ)\geq  Cr\log\left(2\alpha^{-1}\right)\left(\frac{1}{n}+\frac{1}{m}\right)\delta^{-\frac{1}{2}}\sqrt{\lambda_{\max}(C_K)\left\|K\right\|_{\infty}\max\{\|p\|_{L_2(\rho)}^2,\|q\|_{L_2(\rho)}^2\}}.
	$$
	for some sufficiently large positive constant $C$.
	
	Therefore, we finally conclude that there exists a positive constant $C$ such that if
	\begin{align*}
		&\MMD^2(\PP,\QQ)\\
		\geq &C\left[\delta^{-\frac{1}{2}}r\log(2\alpha^{-1})+\delta^{-1}\right]\left(\frac{1}{n}+\frac{1}{m}\right)\sqrt{\lambda_{\max}(C_K)\left\|K\right\|_{\infty}\max\{\|p\|_{L_2(\rho)}^2,\|q\|_{L_2(\rho)}^2\}}\\
		=&C(r,\alpha,\delta)\left(\frac{1}{n}+\frac{1}{m}\right)\sqrt{\lambda_{\max}(C_K)\left\|K\right\|_{\infty}\max\{\|p\|_{L_2(\rho)}^2,\|q\|_{L_2(\rho)}^2\}},
	\end{align*}
	then $P\left(U_{n,m}>\hat{q}_{1-\alpha}\right)\geq 1-3\delta$.
\end{proof}

\begin{proof}[Proof of Theorem \ref{thm:single0_us}]
	We apply Lemma \ref{lem:sk_general} to prove Theorem \ref{thm:single0_us}. As Condition I is satisfied with $\alpha$ and $\delta=\beta/3$, in order to make $P\left(\hat{\eta_{\lambda}^2}>\hat{q}_{1-\alpha}\right)\geq 1-\beta$, it suffices to have
	\begin{align}\label{cond:sk_moderated}
		\eta_{\lambda}^2(\PP,\QQ)\geq C(r,\alpha,\beta)\left(\frac{1}{n}+\frac{1}{m}\right)\sqrt{\lambda_{\max}(C_{K_{\lambda}})\left\|K_{\lambda}\right\|_{\infty}\max\{\|p\|_{L_2(\rho)}^2,\|q\|_{L_2(\rho)}^2\}}.
	\end{align}
	
	On the one hand, note that $\lambda_{\max}(C_{K_{\lambda}})=\lambda_{\max}[(C_K+\lambda\IH)^{-1}C_K]\leq 1$, $\|K_{\lambda}\|_{\infty}\leq M_1\lambda^{-1/(2s)}$, 
	and $\|p\|_{L_2(\rho)}^2,\|q\|_{L_2(\rho)}^2\leq M^2$ for $(\PP,\QQ)\in\Pcal(\Delta(\theta),\theta,M)$.
	
	On the other hand, as shown in \citet{balasubramanian2021optimality},
	$$
	\eta_{\lambda}^2(\PP,\QQ)\geq \frac{1}{4}\|p-q\|_{L_2(\rho)}^2\geq \frac{1}{4}[\Delta(\theta)]^2,\qquad\forall\ (\PP,\QQ)\in\Pcal(\Delta(\theta),\theta,M),
	$$
	as long as 
	\begin{align*}
		\lambda\leq 	
		\begin{cases}
			\frac{[\Delta(\theta)]^2}{2M^2} &\theta=0\\
			\frac{(2M)^{-2\theta}}{8}[\Delta(\theta)]^{2(1+\theta)} &\theta>0
		\end{cases}.
	\end{align*}
	
	With the choice of $\lambda$, there exists a positive constant $C(M,M_0,M_1,r,\alpha,\delta)$ such that
	$$
	\Delta(\theta)\geq C(M,M_0,M_1,r,\alpha,\delta)\left(\frac{1}{n}+\frac{1}{m}\right)^{\frac{2s}{4s+\theta+1}},
	$$
	suffices to ensure that (\ref{cond:sk_moderated}) holds for any $(\PP,\QQ)\in\Pcal(\Delta(\theta),\theta,M)$, from which it follows $\inf_{(\PP,\QQ)\in\Pcal(\Delta(\theta),\theta,M)}P\left(\hat{\eta_{\lambda}^2}>\hat{q}_{1-\alpha}\right)\geq 1-\beta$.
\end{proof}

\begin{proof}[Proof of Corollary \ref{cor:single_cr0}]
	Corollary \ref{cor:single_cr0} follows directly from Theorem \ref{thm:single0_us}. To see this, note that as $R_N\rightarrow \infty$, for any $\alpha,\beta\in(0,1)$, Condition I with $\alpha$ and $\delta=\beta/3$ must hold for sufficiently lagre $N$. Similarly, 
	$\Delta_N(\theta)\geq C(M,M_0,M_1,r,\alpha,\beta)\left(1/n+1/m\right)^{\frac{2s}{4s+\theta+1}}$ is satisfied for sufficiently large $N$, where $M_0$ is the positive constant such that $M_0^{-1}\left(1/n+1/m\right)^{\frac{4s(\theta+1)}{4s+\theta+1}}\leq\lambda_N \leq M_0 \left(1/n+1/m\right)^{\frac{4s(\theta+1)}{4s+\theta+1}}$.
	
	Then based on Theorem \ref{thm:single0_us}, $\inf_{(\PP,\QQ)\in\Pcal(\Delta_N(\theta),\theta,M)}P\left(\hat{\eta_{\lambda}^2}>\hat{q}_{1-\alpha}\right)\geq 1-\beta$ for sufficiently large $N$, from which we conclude that $\inf_{(\PP,\QQ)\in\Pcal(\Delta_N(\theta),\theta,M)}P\left(\hat{\eta_{\lambda}^2}>\hat{q}_{1-\alpha}\right)\rightarrow 1$.
\end{proof}

\begin{proof}[Proof of Lemma \ref{lem:empirical_op}]
	Let $\xi_{\lambda}(w)=(C_K+\lambda\IH)^{-1/2}K_w\otimes K_w (C_K+\lambda\IH)^{-1/2}$. Then
	\begin{align}\label{equation:empirical_co}
		\widetilde{\Delta}(\lambda)=\left(\frac{1}{L(\lambda)}\sum\limits_{l=1}^{L(\lambda)}\Big(\xi_{\lambda}(W_l)-\EE\xi_{\lambda}(W)\Big)+\IH\right)^{-1}-\IH.
	\end{align}
	We first present a Bernstein inequality to bound $\left\|L^{-1}(\lambda)\sum_{l=1}^{L(\lambda)}\Big(\xi_{\lambda}(W_l)-\EE\xi_{\lambda}(W)\Big)\right\|_{op}$ and then show $\left\|\tilde{\Delta}(\lambda)\right\|_{op}$ can be bounded consequently.
	
	\noindent{\bf Step I.} Note that
	
	\begin{enumerate}
		\item $\EE(\xi_{\lambda}(W)-\EE\xi_{\lambda}(W))^2\preceq \EE\xi_{\lambda}^2(W)\preceq \sup\limits_{w}\lambda_{\mathrm{max}}(\xi_{\lambda}(w))\cdot\EE\xi_{\lambda}(W)=\|K_{\lambda}\|_{\infty}C_K(C_K+\lambda\IH)^{-1}$.
		\item $\lambda_{\mathrm{max}}(\xi_{\lambda}(w)-\EE\xi_{\lambda}(W))\leq \lambda_{\mathrm{max}}(\xi_{\lambda}(w))=\|K_{\lambda}\|_{\infty}$
		 and 
		\begin{align*}
			&\lambda_{\min}(\xi_{\lambda}(w)-\EE\xi_{\lambda}(W))\\ \geq &-\lambda_{\max}(\EE\xi_{\lambda}(W))\geq -\EE\lambda_{\max}(\xi_{\lambda}(W))=-\EE K_{\lambda}(W,W)\geq -\|K_{\lambda}\|_{\infty}.
		\end{align*}
		So $\|\xi_{\lambda}(w)-\EE\xi_{\lambda}(W)\|_{op}\leq \|K_{\lambda}\|_{\infty}$. 
	\end{enumerate}
	
	Apply Proposition 3 of \citet{rudi2017generalization} to derive the Bernstein inequality for $$L^{-1}(\lambda)\sum_{l=1}^{L(\lambda)}\left(\xi_{\lambda}(W_l)-\EE\xi_{\lambda}(W)\right),$$
	there exists a positive constant $C$ such that for any $\delta\in \left(0,1\right)$, with probability at least $1-\delta$,
	$$
	\left\|\frac{1}{L(\lambda)}\sum_{l=1}^{L(\lambda)}\left(\xi_{\lambda}(W_l)-\EE\xi_{\lambda}(W)\right)\right\|_{op}\leq C\left(\frac{\|K_{\lambda}\|_{\infty}\beta}{L(\lambda)}+\sqrt{\frac{\|K_{\lambda}\|_{\infty}\beta}{L(\lambda)}}\right),
	$$
	where 
	$$
	\beta=\log\left(\frac{\lambda_{\max}(C_K)+\lambda}{\lambda_{\max}(C_K)}\cdot\frac{C\Ncal(\lambda)}{\delta}\right).
	$$ 
	\noindent{\bf Step II.} It follows from (\ref{equation:empirical_co}) that
	\begin{align*}
		&\lambda_{\mathrm{max}}\left(\widetilde{\Delta}(\lambda)\right)=-\frac{\lambda_{\mathrm{min}}\left(L^{-1}(\lambda)\sum_{l=1}^{L(\lambda)}\left(\xi_{\lambda}(W_l)-\EE\xi_{\lambda}(W)\right)\right)}{\lambda_{\mathrm{min}}\left(L^{-1}(\lambda)\sum_{l=1}^{L(\lambda)}\left(\xi_{\lambda}(W_l)-\EE\xi_{\lambda}(W)\right)\right)+1},\\
		&\lambda_{\mathrm{min}}\left(\widetilde{\Delta}(\lambda)\right)=-\frac{\lambda_{\mathrm{max}}\left(L^{-1}(\lambda)\sum_{l=1}^{L(\lambda)}\left(\xi_{\lambda}(W_l)-\EE\xi_{\lambda}(W)\right)\right)}{\lambda_{\mathrm{max}}\left(L^{-1}(\lambda)\sum_{l=1}^{L(\lambda)}\left(\xi_{\lambda}(W_l)-\EE\xi_{\lambda}(W)\right)\right)+1},
	\end{align*}
	Given $\left\|L^{-1}(\lambda)\sum_{l=1}^{L(\lambda)}\left(\xi_{\lambda}(W_l)-\EE\xi_{\lambda}(W)\right)\right\|_{op}<1$,
	\begin{align*}
		&\lambda_{\mathrm{max}}\left(\widetilde{\Delta}(\lambda)\right)\leq \frac{\left\|L^{-1}(\lambda)\sum_{l=1}^{L(\lambda)}\left(\xi_{\lambda}(W_l)-\EE\xi_{\lambda}(W)\right)\right\|_{op}}{1-\left\|L^{-1}(\lambda)\sum_{l=1}^{L(\lambda)}\left(\xi_{\lambda}(W_l)-\EE\xi_{\lambda}(W)\right)\right\|_{op}},\\
		&\lambda_{\mathrm{min}}\left(\widetilde{\Delta}(\lambda)\right)\geq -\frac{\left\|L^{-1}(\lambda)\sum_{l=1}^{L(\lambda)}\left(\xi_{\lambda}(W_l)-\EE\xi_{\lambda}(W)\right)\right\|_{op}}{1+\left\|L^{-1}(\lambda)\sum_{l=1}^{L(\lambda)}\left(\xi_{\lambda}(W_l)-\EE\xi_{\lambda}(W)\right)\right\|_{op}},
	\end{align*}
	from which it follows that 
	$$
	\left\|\widetilde{\Delta}(\lambda)\right\|_{op}\leq \frac{\left\|L^{-1}(\lambda)\sum_{l=1}^{L(\lambda)}\left(\xi_{\lambda}(W_l)-\EE\xi_{\lambda}(W)\right)\right\|_{op}}{1-\left\|L^{-1}(\lambda)\sum_{l=1}^{L(\lambda)}\left(\xi_{\lambda}(W_l)-\EE\xi_{\lambda}(W)\right)\right\|_{op}}.
	$$
	Therefore, for any $\epsilon>0$, in order to ensure $\left\|\widetilde{\Delta}(\lambda)\right\|_{op}<\epsilon$, it suffices to have $$\left\|L^{-1}(\lambda)\sum_{l=1}^{L(\lambda)}\left(\xi_{\lambda}(W_l)-\EE\xi_{\lambda}(W)\right)\right\|_{op}<\frac{\epsilon}{1+\epsilon}.$$
	Hence, there exists $C(\epsilon)>0$ such that if $L(\lambda)\geq C(\epsilon)\|K_{\lambda}\|_{\infty}\beta$, then 
	$$
	P\left(\left\|\widetilde{\Delta}(\lambda)\right\|_{op}<\epsilon\right)\geq 1-\delta.
	$$
	
	For a sequence of $\lambda_N>0$, for any $\epsilon>0$ and any $\delta\in(0,1)$, observe that
	$$
	\beta_N=\log\left(\frac{\lambda_{\max}(C_K)+\lambda_N}{\lambda_{\max}(C_K)}\cdot\frac{C\Ncal(\lambda_N)}{\delta}\right)\lesssim\max\{\log(\Ncal(\lambda_N)),1\}.
	$$
	If $L_N\gg \|K_{\lambda_N}\|_{\infty}\max\{\log(\Ncal(\lambda_N)),1\}$, then $P\left(\left\|\widetilde{\Delta}(\lambda_N)\right\|_{op}<\epsilon\right)\geq 1-\delta
	$
	must be satisfied for sufficiently large $N$. Hence, $\left\|\widetilde{\Delta}(\lambda_n)\right\|_{op}\stackrel{p}{\rightarrow} 0$.
\end{proof}

\begin{proof}[Proof of Theorem \ref{thm:single_us}]
	Recall that in Lemma \ref{lem:sk_general} the underlying assumption is that the reproducing kernel $K$ be deterministic. However, since $\bW_L$ is independent of $\bm{\sigma}_R=(\sigma^{(1)},\sigma^{(2)},\ldots,\sigma^{(R)})$ and $\bZ_N$, similar result still holds when we consider the empirical moderated kernel $\KA$ and the conditional probability given $\bW_L$. Namely, under Condition I of $R$, if
	\begin{align}\label{cond:smk}
		\eA^2(\PP,\QQ)\geq C\left(\frac{1}{n}+\frac{1}{m}\right)\sqrt{\lambda_{\max}(C_{\KA})\left\|\KA\right\|_{\infty}\max\{\|p\|_{L_2(\rho)}^2,\|q\|_{L_2(\rho)}^2\}},
	\end{align}
	with $C=C(r,\alpha,\delta)$ in Lemma \ref{lem:sk_general}, then 
	$$
	P\left(\left.\widehat{\eA^2}>\hat{q}_{1-\alpha}\right|\bW_L\right)\geq 1-3\delta.
	$$
	
	Under Condition II of $L(\lambda)$, Lemma \ref{lem:empirical_op} ensures that $P\left(\left\|\tilde{\Delta}(\lambda)\right\|_{op}\leq 1/3\right)\geq 1-\delta$. Therefore, if (\ref{cond:smk}) holds for $\bW_L$ such that $\left\|\tilde{\Delta}(\lambda)\right\|_{op}\leq 1/3$,
	\begin{align*}
		P\left(\widehat{\eA^2}>\widehat{q}_{1-\alpha}\right)\geq& P\left(\left.\widehat{\eA^2}>\widehat{q}_{1-\alpha}\right|\left\|\tilde{\Delta}(\lambda)\right\|_{op}\leq 1/3\right)\cdot P\left(\left\|\tilde{\Delta}(\lambda)\right\|_{op}\leq 1/3\right)\\
		\geq &(1-3\delta)\cdot(1-\delta)\\
		\geq &1-4\delta.
	\end{align*}
	Hence the result of Theorem \ref{thm:single_us} holds with $\beta=4\delta$.
	
	The reason for focusing only on the cases when $\left\|\tilde{\Delta}(\lambda)\right\|_{op}\leq 1/3$ is as follows.
	Recall that $$
	\left(1-\left\|\tilde{\Delta}(\lambda)\right\|_{op}\right)(C_K+\lambda\IH)^{-1}\preceq\left(\hat{C}_K+\lambda\IH\right)^{-1}\preceq \left(1+\left\|\tilde{\Delta}(\lambda)\right\|_{op}\right)(C_K+\lambda\IH)^{-1}.$$
	When $\left\|\tilde{\Delta}(\lambda)\right\|_{op}\leq 1/3$, $\left(\hat{C}_K+\lambda\IH\right)^{-1}$ and $\left(C_K+\lambda\IH\right)^{-1}$ are of the same order. Therefore, it is expected that (\ref{cond:smk}) stated in terms of the empirical moderated kernel $\KA$ is equivalent to the one stated in terms of the  moderated kernel $K_{\lambda}$ up to a positive constant. The rest of this proof shall be completed by  verifying this idea rigorously. 
	
	Note that
	\begin{enumerate}
		\item $\eA^2(\PP,\QQ)=\left\langle \mu_{\PP}-\mu_{\QQ},\left(\hat{C}_K+\lambda\IH\right)^{-1}(\mu_{\PP}-\mu_{\QQ})\right\rangle\geq \left(1-\left\|\tilde{\Delta}(\lambda)\right\|_{op}\right)\eta_{\lambda}^2(\PP,\QQ),$
		\item $\lambda_{\max}(C_{\KA})=\lambda_{\max}\left[\left(\hat{C}_K+\lambda\IH\right)^{-1}C_K\right]\leq \left(1+\left\|\tilde{\Delta}(\lambda)\right\|_{op}\right)\lambda_{\max}(C_{K_{\lambda}})$
		\\\text{}\\
		where $\lambda_{\max}(C_{K_{\lambda}})=\lambda_{\max}\left[\left(C_K+\lambda\IH\right)^{-1}C_K\right]\leq 1$,
		\item $\|\KA\|_{\infty}=\sup\limits_{x\in\Xcal}\left\langle K_x,\left(\hat{C}_K+\lambda\IH\right)^{-1}K_x\right\rangle\leq \left(1+\left\|\tilde{\Delta}(\lambda)\right\|_{op}\right)\|K_{\lambda}\|_{\infty}$.
	\end{enumerate}
	
	The above three inequalities ensure that under the cases when $\left\|\tilde{\Delta}(\lambda)\right\|_{op}\leq 1/3$, (\ref{cond:smk}) holds if 
	\begin{align}\label{cond:spmk}
		\eta_{\lambda}^2(\PP,\QQ)\geq 2C(r,\alpha,\delta)\left(\frac{1}{n}+\frac{1}{m}\right)\sqrt{\lambda_{\max}(C_{K_{\lambda}})\left\|K_{\lambda}\right\|_{\infty}\max\{\|p\|_{L_2(\rho)}^2,\|q\|_{L_2(\rho)}^2\}},
	\end{align}
	
	Based on the same arguments as in the proof of Theorem \ref{thm:single0_us}, we show that with the choice of $\lambda$, there exists a positive constant $C(M,M_0,M_1,r,\alpha,\delta)$ such that
	$$
	\Delta(\theta)\geq C(M,M_0,M_1,r,\alpha,\delta)\left(\frac{1}{n}+\frac{1}{m}\right)^{\frac{2s}{4s+\theta+1}},
	$$
	suffices to ensure (\ref{cond:spmk}), which then guarantees that $P\left(\widehat{\eA^2}>\hat{q}_{1-\alpha}\right)\geq 1-4\delta$. To complete the proof, we simply choose $\delta=\beta/4$.
\end{proof}

\begin{proof}[Proof of Corollary \ref{cor:single_cr}]
	Corollary \ref{cor:single_cr} follows directly from Theorem \ref{thm:single_us}. 
	
	Since $\lambda_N\asymp \left(1/n+1/m\right)^{\frac{4s(\theta+1)}{4s+\theta+1}}$, there exists $M_0\geq 1$ such that 	$M_0^{-1}\left(1/n+1/m\right)^{\frac{4s(\theta+1)}{4s+\theta+1}}\leq\lambda \leq M_0 \left(1/n+1/m\right)^{\frac{4s(\theta+1)}{4s+\theta+1}}$. For any $\alpha,\beta\in(0,1)$, since $R_N\rightarrow \infty$, $L_N\gg \lambda_N^{-\frac{1}{2s}}\log(\lambda_N^{-1})$ and $
	\Delta_N(\theta)\left/\left(1/n+1/m\right)^{\frac{2s}{4s+\theta+1}}\right.\rightarrow \infty
	$, Condition I and Condition II with $\alpha$ and $\delta=\beta/4$ as well as $
	\Delta_N(\theta)\geq C(M,M_0,M_1,r,\alpha,\beta)\left(1/n+1/m\right)^{\frac{2s}{4s+\theta+1}}$ must hold for sufficiently large $N$. 
	
	Therefore, Theorem \ref{thm:single_us} ensures that $
	\inf_{(\PP,\QQ)\in\Pcal(\Delta_N(\theta),\theta,M)}P\left(\hat{\eA^2}>\hat{q}_{1-\alpha}\right)\geq 1-\beta$ for sufficiently large $N$, from which we conclude that $\inf_{(\PP,\QQ)\in\Pcal(\Delta_N(\theta),\theta,M)}P\left(\hat{\eA^2}>\hat{q}_{1-\alpha}\right)\rightarrow 1$.
\end{proof}

\begin{proof}[Proof of Theorem \ref{thm:lower_bound}]
	The key fact is that the two-sample test problem is at least as difficult as the one-sample test problem. See more explanation in \citet{li2024optimality}. And then the result follows directly from the lower-bound result in \citet{balasubramanian2021optimality}.
\end{proof}

\begin{proof}[Proof of Theorem \ref{thm:adapt_us}]
	In this proof, we shall write $\KA$ as $\KA(\lambda)$ when it is necessary to emphasize its dependence on $\lambda$ and denote $(1/n+1/m)^{-1}$ by $\tilde{N}$ for notation-wise simplicity.
	
	The way of proving Theorem \ref{thm:adapt_us} is similar to that of proving Theorem \ref{thm:single_us}. Under the condition of $L(\lambda)$, $P\left(\left\|\tilde{\Delta}(\lambda)\right\|_{op}\leq 1/3\right)\geq 1-\delta$ for any $\lambda\in\Lambda$. Thus, if for some $\lambda\in\Lambda$, when $\left\|\tilde{\Delta}(\lambda)\right\|_{op}\leq 1/3$, (\ref{cond:adapt_general}) is satisfied with $K=\KA(\lambda)$,
	then Lemma \ref{lem:adapt_general} ensures that
	$$
	P\left(\tilde{T}>\hat{q}_{1-\alpha}\right)\geq (1-3\delta)\cdot(1-\delta)\geq 1-4\delta.
	$$
	
	For any $(\PP,\QQ)\in\Pcal(\Delta(\theta),\theta,M)$, we consider $\lambda=\lambda^*(\theta)$ defined below. Let $$\lambda(\theta)=\left(\frac{\log\log\tilde{N}}{N}\right)^{\frac{4s(\theta+1)}{4s+\theta+1}},\quad  \lambda^*(\theta)=\sup\{\lambda\in \Lambda:\lambda\leq \lambda(\theta)\}.$$ Considering that $\min\Lambda\leq \lambda(\theta)\leq \max\Lambda$, it immediately follows that
	$$
	\frac{1}{2}\lambda(\theta)\leq \lambda^*(\theta)\leq \lambda(\theta).
	$$
	
	As shown in the proof of Theorem \ref{thm:single_us}, for $\KA=\KA(\lambda^*(\theta))$, 
	$$
	\eA^2(\PP,\QQ)\geq \left(1-\left\|\tilde{\Delta}(\lambda^*(\theta))\right\|_{op}\right)\eta_{\lambda^*(\theta)}^2(\PP,\QQ),
	$$
	and
	\begin{align*}
		\lambda_{\max}(C_{\KA})\leq \left(1+\left\|\tilde{\Delta}(\lambda^*(\theta))\right\|_{op}\right), \|\KA\|_{\infty}\leq \left(1+\left\|\tilde{\Delta}(\lambda^*(\theta))\right\|_{op}\right)\|K_{\lambda^*(\theta)}\|_{\infty}.
	\end{align*}
	
	Also note that with the choice of $\Lambda$,
	$$
	|\Lambda|= 1+\log_2\left(\max\Lambda/\min\Lambda\right)\lesssim \log[(\min\Lambda)^{-1}]\lesssim 4s\log\tilde{N}.
	$$
	Hence  the right side of (\ref{cond:adapt_general}) is bounded above by
	\begin{align}
		&C\left(1+\left\|\tilde{\Delta}(\lambda^*(\theta))\right\|_{op}\right)\tilde{N}^{-1}\cdot\notag\\
		&\Big\{\left[\delta^{-1}+r\log(2|\Lambda|\alpha^{-1})\right]M\|K_{\lambda^*(\theta)}\|_{\infty}^{\frac{1}{2}}\notag\\
		&\quad+r\log(2|\Lambda|\alpha^{-1})\delta^{-\frac{1}{4}}\left[M^{\frac{3}{4}}N^{-\frac{1}{4}}\|K_{\lambda^*(\theta)}\|_{\infty}^{\frac{5}{8}}+M^{\frac{1}{2}}N^{-\frac{1}{2}}\|K_{\lambda^*(\theta)}\|_{\infty}^{\frac{3}{4}}\right]\Big\}\notag\\
		\leq &C\left[\delta^{-1}+r\log(2|\Lambda|\alpha^{-1})\right]MM_1^{\frac{1}{2}}\left(\frac{\log\log\tilde{N}}{\tilde{N}}\right)^{-\frac{(\theta+1)}{4s+\theta+1}}\tilde{N}^{-1}\notag\\
		&+Cr\log(2|\Lambda|\alpha^{-1})\delta^{-\frac{1}{4}}M^{\frac{3}{4}}M_1^{\frac{5}{8}}N^{-\frac{1}{4}}\left(\frac{\log\log\tilde{N}}{\tilde{N}}\right)^{-\frac{5(\theta+1)}{4(4s+\theta+1)}}\tilde{N}^{-1}\notag\\
		&+Cr\log(2|\Lambda|\alpha^{-1})\delta^{-\frac{1}{4}}M^{\frac{1}{2}}M_1^{\frac{3}{4}}N^{-\frac{1}{2}}\left(\frac{\log\log\tilde{N}}{\tilde{N}}\right)^{-\frac{3(\theta+1)}{2(4s+\theta+1)}}\tilde{N}^{-1}\notag\\
		=&C(s,M,M_1,r,\alpha,\delta)\left(\tilde{N}^{-\frac{6s}{4s+\theta+1}}\left(\log\log\tilde{N}\right)^{\frac{8s-\theta-1}{2(4s+\theta+1)}}+\tilde{N}^{-\frac{5s}{4s+\theta+1}}\left(\log\log\tilde{N}\right)^{\frac{16s-\theta-1}{4(4s+\theta+1)}}\right)+\notag\\
		&CMM_1^{\frac{1}{2}}\left[\delta^{-1}+r\log(8s\alpha^{-1})+r\log\log\tilde{N}\right]\tilde{N}^{-\frac{4s}{4s+\theta+1}}\left(\log\log\tilde{N}\right)^{-\frac{\theta+1}{4s+\theta+1}}\notag\\
		=&CMM_1^{\frac{1}{2}}r\left(\frac{\log\log\tilde{N}}{\tilde{N}}\right)^{\frac{4s}{4s+\theta+1}}+C(s,M,M_1,r,\alpha,\delta)\cdot\notag\\
		&\bigg(\tilde{N}^{-\frac{4s}{4s+\theta+1}}\left(\log\log\tilde{N}\right)^{-\frac{\theta+1}{4s+\theta+1}}+\tilde{N}^{-\frac{6s}{4s+\theta+1}}\left(\log\log\tilde{N}\right)^{\frac{8s-\theta-1}{2(4s+\theta+1)}}\notag\\
		&\quad+\tilde{N}^{-\frac{5s}{4s+\theta+1}}\left(\log\log\tilde{N}\right)^{\frac{16s-\theta-1}{4(4s+\theta+1)}}\bigg)\label{cond:moderated_adapt}\\
		\leq &C(s,M,M_1,r,\alpha,\delta)\left(\frac{\log\log\tilde{N}}{\tilde{N}}\right)^{\frac{4s}{4s+\theta+1}}\notag.
	\end{align}
	
	Similarly to the proof of Theorem \ref{thm:single_us}, by supposing $\Delta(\theta)\geq C(\tilde{N}^{-1}\log\log\tilde{N})^{\frac{2s}{4s+\theta+1}}$ for a sufficiently large positive constant $C=C(s,M,M_1,r,\alpha,\delta)$,
	we can ensure
	$$
	\eta_{\lambda^*(\theta)}^2(\PP,\QQ)\geq \frac{1}{4}\|p-q\|_{L_2(\rho)}^2\geq \frac{1}{4}[\Delta(\theta)]^2,\qquad\forall\ (\PP,\QQ)\in\Pcal(\Delta(\theta),\theta,M),
	$$
	and (\ref{cond:adapt_general}) both hold, from which it follows that $P\left(\tilde{T}>\hat{q}_{1-\alpha}\right)\geq 1-4\delta$. Set $\delta=\beta/4$ to complete the proof.
	
\end{proof}

\begin{proof}[Proof of Corollary \ref{cor:adapt_cr}]
	Although Corollary \ref{cor:adapt_cr} does not follow directly from Theorem \ref{thm:adapt_us}, it can be proved using arguments in the proof of Theorem \ref{thm:adapt_us}. The key fact is that in (\ref{cond:moderated_adapt}), what really dominates as $N\rightarrow \infty$ is the first term, $CMM_1^{\frac{1}{2}}r\left(\log\log\tilde{N}/\tilde{N}\right)^{\frac{4s}{4s+\theta+1}}$. 
	
	Based on this fact, similarly to the proof of Theorem \ref{thm:adapt_us}, we can show that under the conditions of $R_N$ and $L_N(\lambda)$ for $\lambda\in\Lambda_N$, for any $\alpha,\beta\in(0,1)$, $$\inf_{(\PP,\QQ)\in\Pcal(\Delta_N(\theta),\theta,M)}P\left(\tilde{T}>\hat{q}_{1-\alpha}\right)\geq 1-\beta.$$
	This ensures that $
	\inf_{(\PP,\QQ)\in\Pcal(\Delta_N(\theta),\theta,M)}P\left(\tilde{T}>\hat{q}_{1-\alpha}\right)\rightarrow 1.
	$
\end{proof}

\subsection{Auxiliary Lemmas and Their Proofs}
The following lemmas will be used in the proof of Lemma \ref{lem:sk_general}. Recall that for a general positive definite kernel $K$,
$$U_{n,m}=\frac{1}{n(n-1)}\sum\limits_{1\leq i\neq j\leq n}K(X_i,X_j)-\frac{2}{mn}\sum\limits_{i=1}^n\sum\limits_{j=1}^m K(X_i,Y_j)+\frac{1}{m(m-1)}\sum\limits_{1\leq i\neq j\leq m}K(Y_i,Y_j),$$
is the test statistic in U-statistic type, and $U_{n,m}^{\sigma}=U_{n,m}(\bZ_N^{\sigma})$ is the test statistic based on permuted data. 
\begin{lemma}\label{lem:tp2}
For any $\alpha,\delta\in(0,1)$, 
$$
P\left(U_{n,m}>\hat{q}_{1-\alpha}\right)\geq P\left(\MMD^2(\PP,\QQ)\geq \sqrt{\delta^{-1}\var\left(U_{n,m}\right)}+\hat{q}_{1-\alpha}\right)-\delta.
$$
\end{lemma}

\begin{proof}
We have
\begin{align*}
	P\left(U_{n,m}>\hat{q}_{1-\alpha}\right)
	\geq &P\left(\MMD^2(\PP,\QQ)\geq \sqrt{\delta^{-1}\var\left(U_{n,m}\right)}+\hat{q}_{1-\alpha}\right)\\
	&+P\left(U_{n,m}> \MMD^2(\PP,\QQ)-\sqrt{\delta^{-1}\var\left(U_{n,m}\right)}\right)-1\\
	\geq &P\left(\MMD^2(\PP,\QQ)\geq \sqrt{\delta^{-1}\var\left(U_{n,m}\right)}+\hat{q}_{1-\alpha}\right)-\delta,
\end{align*}
where the last step is guaranteed by the Markov inequality.
\end{proof}

\begin{lemma}\label{lem:tpk}
	For any $f\in L_2(\rho)$,
	$$
	\int K^2(x,x')f(x)f(x')d\rho(x)d\rho(x')\leq \lambda_{\max}(C_K)\|K\|_{\infty}\|f\|_{L_2(\rho)}^2. 
	$$
\end{lemma}

\begin{proof}
We present a Cauchy-Schwarz inequality in operator type. 

Let 
$$
C_K(f^2)=\int K_x\otimes K_xf^2(x)d\rho(x),\ C_K(f)=\int K_x\otimes K_x f(x)d\rho(x). 
$$
For a linear operator $T$ on $\Hcal(K)$, denote its adjoint operator with $T^*$. Then
\begin{align*}
	0\preceq&\int (f(x)\IH-T^*)K_x\otimes K_x (f(x)\IH-T)d\rho(x)\\
	=&\int K_x\otimes K_xf^2(x)d\rho(x)-T^*\int K_x\otimes K_xf(x)d\rho(x)-\int K_x\otimes K_xf(x)d\rho(x) T\\&+T^*\int K_x\otimes K_xd\rho(x)T\\
	=&C_K(f^2)-T^*C_K(f)-C_K(f)T+T^*C_KT.
\end{align*}
In particular, let $T=(C_K+\lambda\IH)^{-1}C_K(f)$ for any $\lambda>0$. Then 
\begin{align*}
	C_K(f^2)\succeq &C_K(f)[2(C_K+\lambda \IH)^{-1}-(C_K+\lambda \IH)^{-2}C_K]C_K(f)\\
	\succeq &C_K(f)(C_K+\lambda \IH)^{-1}C_K(f)\\
	\succeq &[\lambda_{\max}(C_K+\lambda\IH)]^{-1}[C_K(f)]^2\\
	=&[\lambda_{\max}(C_K)+\lambda]^{-1}[C_K(f)]^2.
\end{align*}
Let $\lambda\rightarrow 0$. Then we get 
$$
[\lambda_{\max}(C_K)]C_K(f^2)\succeq [C_K(f)]^2.
$$
Therefore,
\begin{align*}
	\int K^2(x,x')f(x)f(x')d\rho(x)d\rho(x')=&\tr\{[C_K(f)]^2\}\\
	\leq &\lambda_{\max}(C_K)\tr[C_K(f^2)]\\
	=&\lambda_{\max}(C_K)\int K(x,x)f^2(x)d\rho(x)\\
	\leq &\lambda_{\max}(C_K)\|K\|_{\infty}\|f\|_{L_2(\rho)}^2.
\end{align*}
\end{proof}

\begin{lemma}\label{lem:var_ctrl}
The variance of $U_{n,m}$ has the following bound:
\begin{align*}
	\var\left(U_{n,m}\right)
	\lesssim&\MMD^2(\PP,\QQ)\cdot \sqrt{\left(\frac{1}{n}+\frac{1}{m}\right)^2\lambda_{\max}(C_K)\|K\|_{\infty}\max\left\{\|p\|_{L_2(\rho)}^2,\|q\|_{L_2(\rho)}^2\right\}}\\&+\left(\frac{1}{n}+\frac{1}{m}\right)^2\lambda_{\max}(C_K)\|K\|_{\infty}\max\left\{\|p\|_{L_2(\rho)}^2,\|q\|_{L_2(\rho)}^2\right\}.
\end{align*}
\end{lemma}

\begin{proof}
To begin with,
\begin{align*}
	&\var\left(U_{n,m}\right)\\\lesssim &\left(\frac{1}{n}+\frac{1}{m}\right)^2\max\left\{\EE K^2(X,X'),\EE K^2(Y,Y')\right\}+\\
	&\left(\frac{1}{n}+\frac{1}{m}\right)\max\left\{\EE\left\langle\mu_{\PP}-\mu_{\QQ},K_{X}\right\rangle^2,\EE\left\langle\mu_{\PP}-\mu_{\QQ},K_{Y}\right\rangle^2\right\}.
\end{align*}

Observe that
\begin{align*}
	\EE\left\langle\mu_{\PP}-\mu_{\QQ},K_{X}\right\rangle^2=&\tr[(\EE K_X\otimes K_X) (\mu_{\PP}-\mu_{\QQ})\otimes (\mu_{\PP}-\mu_{\QQ})]\\
	\leq &\sqrt{\tr[(\EE K_X\otimes K_X)^2]}\cdot \sqrt{\tr\left\{[(\mu_{\PP}-\mu_{\QQ})\otimes (\mu_{\PP}-\mu_{\QQ})]^2\right\}}\\
	=&\sqrt{\EE K^2(X,X')}\cdot \MMD^2(\PP,\QQ),
\end{align*}
where the inequality holds due to Cauchy-Schwarz inequality. Similarly, $$\EE\left\langle\mu_{\PP}-\mu_{\QQ},K_{Y}\right\rangle^2\leq \sqrt{\EE K^2(Y,Y')}\cdot \MMD^2(\PP,\QQ).$$

As Lemma \ref{lem:tpk} indicates,
\begin{align*}
	\EE K^2(X,X')\leq\lambda_{\max}(C_K)\|K\|_{\infty}\|p\|_{L_2(\rho)}^2,\ \EE K^2(Y,Y')\leq\lambda_{\max}(C_K)\|K\|_{\infty}\|q\|_{L_2(\rho)}^2,
\end{align*}
from which we derive the upper bound of $\var(U_{n,m})$.
\end{proof}

Under the null hypothesis, 
$$
\var(U_{n,m})\approx 2\left(\frac{1}{n}+\frac{1}{m}\right)^2\EE \bar{K}^2(X,X'),
$$
where
$$
\EE \bar{K}^2(X,X')=\EE K^2(X,X')-2\EE\{\EE[K(X,X')|X]^2\}+[\EE K(X,X')]^2.
$$ 
Then 
\begin{align}\label{expr:sample_variance}
	\hat{s}^2=&\hat{s}^2(\bZ_N)\notag\\
	:=&\frac{1}{N(N-1)}\sum\limits_{1\leq i\neq j\leq N}K^2(Z_i,Z_j)-\frac{2}{N}\sum\limits_{i=1}^N\left[\frac{1}{N-1}\sum\limits_{j\neq i}K(Z_i,Z_j)\right]^2\notag\\&+\left[\frac{1}{N(N-1)}\sum\limits_{1\leq i\neq j\leq N}K(Z_i,Z_j)\right]^2,
\end{align}
is a consistent estimator of $\EE \bar{K}^2(X,X')$ and it is guaranteed that $\hat{s}^2\geq 0$. Moreover, $\hat{s}^2$ is invariant under permutation, \ie, $\hat{s}^2(\bZ_N)=\hat{s}^2(\bZ_N^{\sigma})$ for any permutation $\sigma$. 

The next lemma presents a tail probability bound of $U_{n,m}^{\sigma}$ given $\bZ_N$. 
It is a refined version of Theorem 6.1 in \citet{kim2022minimax}. What really differs this result from Theorem 6.1 in \citet{kim2022minimax} is that (\ref{ineq:tail_prob_bd}) is presented in terms of $\hat{s}^2$ rather than $\tilde{s}^2=\sum_{1\leq i\neq j\leq N}K^2(Z_i,Z_j)/(N(N-1))$.
\begin{lemma}\label{lem:tail_prob_bd}
There exists a positive constant $C$ such that for any $t\geq 0$,
\begin{align}\label{ineq:tail_prob_bd}
	P_{\sigma}\left(\left.\left(\frac{1}{n}+\frac{1}{m}\right)^{-1}\hat{s}^{-1}U_{n,m}^{\sigma}\geq t\right|\bZ_N\right)\leq \exp(-C\min\{(t/r)^2,t/r\}).
\end{align}
Let $F^{-1}(\cdot)$ be the inverse cumulative distribution function of $U_{n,m}^{\sigma}$ given $\bZ_N$. Then the above tail probability bound ensures that 
\begin{align*}
	F^{-1}(1-\alpha)\lesssim &\left(\frac{1}{n}+\frac{1}{m}\right)\hat{s}r\max\left\{\log\left(\alpha^{-1}\right),\sqrt{\log\left(\alpha^{-1}\right)}\right\},
\end{align*}
for any $\alpha\in(0,1)$.
\end{lemma}
Here we add the subscript $\sigma$ to $P(\cdot|\bZ_N)$ to emphasize that the randomness comes from $\sigma$. Similarly, we write (conditional) probabilities and (conditional) expectations with other subscripts.

\begin{proof}
We borrow some notations from \citet{kim2022minimax}. Let
$$
K_{ts}((x,x');(y,y'))=K(x,x')-K(x,y')-K(x',y)+K(y,y').
$$Let $L$ be an $n$-tuple uniformly drawn without replacement from $\{1,\ldots,m\}$. Let $\zeta=(\zeta_1,\ldots,\zeta_n)$, where $\zeta_1,\ldots,\zeta_n$ are i.i.d. Rademacher random variables. Also borrow the following notations: $\widetilde{U}_{n,m}^{\sigma,L}$ and $\widetilde{U}_{n,m}^{\sigma,L,\zeta}$. Then as shown in \citet{kim2022minimax},
$$
U_{n,m}^{\sigma}=\EE_{L}\left[\left.\widetilde{U}_{n,m}^{\sigma,L}\right|\bZ_N,\sigma\right],\quad \widetilde{U}_{n,m}^{\sigma,L}\stackrel{d}{=}\widetilde{U}_{n,m}^{\sigma,L,\zeta}\ (\text{given}\ \bZ_N,L).
$$
By the Chernoff bound, for any $\lambda>0$,
\begin{align*}
	P_{\sigma}\left(U_{n,m}^{\sigma}\geq t|\bZ_N\right)\leq \exp(-\lambda t)\EE_{\sigma,L,\zeta}[\exp(\lambda\widetilde{U}_{n,m}^{\sigma,L,\zeta})|\bZ_N],
\end{align*}
where 
$$
\widetilde{U}_{n,m}^{\sigma,L,\zeta}=\frac{1}{n(n-1)}\sum\limits_{1\leq i\neq j\leq n}\zeta_i\zeta_jK_{ts}\left(Z_{\sigma(i)},Z_{\sigma(j)};Z_{\sigma(n+l_{i})},Z_{\sigma(n+l_j)}\right).
$$
Now we need to bound $\EE_{\zeta}[\exp(\lambda\widetilde{U}_{n,m}^{\sigma,L,\zeta})|\bZ_N,\sigma,L]$
following arguments in Section 6.2 of \citet{vershynin2018high}, which suggests that there exist positive constants $c$ and $C$ such that
$$
\EE_{\zeta}[\exp(\lambda\widetilde{U}_{n,m}^{\sigma,L,\zeta})|\bZ_N,\sigma,L]\leq \exp(C\lambda^2\|A(\bZ_N,\sigma,L)\|_{F}^2),
$$
given that $|\lambda|\leq c/\|A(\bZ_N,\sigma,L)\|_{op}$. Here $A(\bZ_N,\sigma,L)=(a_{ij})_{1\leq i,j\leq n}$ where 
$$
a_{ij}=\begin{cases}
	0,\quad i=j\\
	\frac{1}{n(n-1)}K_{ts}\left(Z_{\sigma(i)},Z_{\sigma(j)};Z_{\sigma(n+l_{i})},Z_{\sigma(n+l_j)}\right),\quad i\neq j.
\end{cases}
$$
So for $|\lambda|\leq c/\sup\limits_{\sigma,L}\|A(\bZ_N,\sigma,L)\|_{op}$,
$$
\EE_{\zeta}[\exp(\lambda\widetilde{U}_{n,m}^{\sigma,L,\zeta})|\bZ_N,\sigma,L]\leq \exp(C\lambda^2\|A(\bZ_N,\sigma,L)\|_{F}^2)\leq \exp\left(C\lambda^2\sup\limits_{\sigma,L}\|A(\bZ_N,\sigma,L)\|_{F}^2\right).
$$
So we must have
\begin{align*}
	P_{\sigma}\left(U_{n,m}^{\sigma}\geq t|\bZ_N\right)\leq&\inf\limits_{0<\lambda\leq c/\sup\limits_{\sigma,L}\|A\|_{op}}\exp\left(-\lambda t+C\lambda^2\sup\limits_{\sigma,L}\|A\|_{F}^2\right)\\
	\leq &\exp\left(-C
	\min\left\{\frac{t^2}{\sup\limits_{\sigma,L}\|A\|_{F}^2},\frac{t}{\sup\limits_{\sigma,L}\|A\|_{op}}\right\}\right)\\
	\leq &\exp\left(-C
	\min\left\{\frac{t^2}{\sup\limits_{\sigma,L}\|A\|_{F}^2},\frac{t}{\sup\limits_{\sigma,L}\|A\|_{F}}\right\}\right).
\end{align*}

The next step is to bound $\sup_{\sigma,L}\|A(Z_n,\sigma,L)\|_{F}^2$ from above. This is what really differentiates the refined version from Theorem 6.1 in \citet{kim2022minimax}.

The following conditional expectation shall always be conditional on $\bZ_N$. For notation-wise simplicity, we will not write $\bZ_N$ explicitly. Let $(I,J)$ be the random variable drawn uniformly from $\{(i,j):1\leq i,j\leq N,\ i\neq j\}$. Let 
\begin{align*}
	&f(I,J)=K(Z_I,Z_J),\\
	&f(I)=\EE[f(I,J)|I]=\frac{1}{N-1}\sum\limits_{1\leq j\leq N,j\neq I}f(I,j),\\
	&\mu=\EE f(I,J)=\frac{1}{N(N-1)}\sum\limits_{1\leq i,j\leq N,i\neq j}f(i,j).
\end{align*}
Let 
$$
g(I,J)=f(I,J)-f(I)-\EE[f(I,J)-f(I)|J]=f(I,J)-f(I)-f(J)+\EE[f(I)|J],
$$
where
$$
\EE[f(I)|J]=\frac{1}{N-1}\sum\limits_{1\leq i\leq N,i\neq J}f(i)=\frac{1}{N-1}\left(\sum\limits_{1\leq i\leq N}f(i)-f(J)\right)=\frac{N}{N-1}\mu-\frac{1}{N-1}f(J).
$$
So
$$
g(I,J)=f(I,J)-f(I)-\frac{N}{N-1}f(J)+\frac{N}{N-1}\mu,
$$
Therefore, 
$$
g(i,j)-g(i,j_1)-g(i_1,j)+g(i_1,j_1)=f(i,j)-f(i_1,j)-f(i,j_1)+f(i_1,j_1)=K_{ts}(Z_i,Z_j;Z_{i_1},Z_{j_1}).
$$
And hence
$$
K_{ts}^2(Z_i,Z_j;Z_{i_1},Z_{j_1})\lesssim g^2(i,j)+g^2(i,j_1)+g^2(i_1,j)+g^2(i_1,j_1).
$$
So for every given $\sigma$ and $L$, 
\begin{align*}
	\|A\|_{F}^2\lesssim &\frac{1}{n^2(n-1)^2}\left[\sum\limits_{1\leq i\neq j\leq n}g^2(\sigma(i),\sigma(j))+\sum\limits_{1\leq i\neq j\leq n}g^2(\sigma(i),\sigma(n+l_j))\right.\\&\left.+\sum\limits_{1\leq i\neq j\leq n}g^2(\sigma(n+l_i),\sigma(j))+\sum\limits_{1\leq i\neq j\leq n}g^2(\sigma(n+l_i),\sigma(n+l_j))\right]\\
	\leq &\frac{1}{n^2(n-1)^2}\sum\limits_{1\leq i\neq j\leq N}g^2(i,j):=\Sigma^2.
\end{align*}
Therefore, we have
$$
P_{\sigma}\left(U_{n,m}^{\sigma}>t|\bZ_N\right)
\leq \exp\left(-C
\min\left\{\frac{t^2}{\Sigma^2},\frac{t}{\Sigma}\right\}\right).
$$

Observe that
\begin{align*}
	\frac{1}{N(N-1)}\sum\limits_{1\leq i\neq j\leq N}g^2(i,j)=\EE g^2(I,J)=&\EE (f(I,J)-f(I))^2-\EE(f(J)-\EE[f(I)|J])^2\\
	=&\EE f^2(I,J)-\EE f^2(I)-\frac{N^2}{(N-1)^2}(\EE f^2(J)-\mu^2)\\
	\leq &\EE f^2(I,J)-2\EE f^2(I)+\mu^2=\hat{s}^2.
\end{align*}
Hence 
$$
P_{\sigma}\left(\left.\left(\frac{1}{n}+\frac{1}{m}\right)^{-1}\hat{s}^{-1}U_{n,m}^{\sigma}\geq t\right|\bZ_N\right)\leq \exp(-C
\min\{C^2(n,m)t^2,C(n,m)t\}),
$$
where
$$
C(n,m)=\left(\frac{1}{n}+\frac{1}{m}\right)\frac{n(n-1)}{\sqrt{N(N-1)}}\geq \frac{n}{2m}\geq (2r)^{-1}.
$$
Hence
$$
P_{\sigma}\left(\left.\left(\frac{1}{n}+\frac{1}{m}\right)^{-1}\hat{s}^{-1}U_{n,m}^{\sigma}\geq t\right|\bZ_N\right)\leq \exp(-C
\min\{(t/r)^2,t/r\}),
$$
from which it follows that
$$
F^{-1}(1-\alpha)\lesssim \left(\frac{1}{n}+\frac{1}{m}\right)\hat{s}r\max\left\{\log\left(\alpha^{-1}\right),\sqrt{\log\left(\alpha^{-1}\right)}\right\}.
$$

\end{proof}

\begin{lemma}\label{lem:permutation_bd}
	For any $\alpha,\delta\in(0,1)$, suppose that Condition I holds. Then with probability at least $1-2\delta$,
	$$
	\hat{q}_{1-\alpha}\lesssim r\log\left(2\alpha^{-1}\right)\left(\frac{1}{n}+\frac{1}{m}\right)\delta^{-\frac{1}{2}}\sqrt{\lambda_{\max}(C_K)\left\|K\right\|_{\infty}\max\{\|p\|_{L_2(\rho)}^2,\|q\|_{L_2(\rho)}^2\}}.
	$$
\end{lemma}

\begin{proof}
Based on Lemma \ref{lem:monte_carlo_quantile} and Lemma \ref{lem:tail_prob_bd}, if 
Condition I holds, with probability at least $1-\delta$, 
\begin{align*}
	\hat{q}_{1-\alpha}\leq F^{-1}\left(1-\frac{\alpha}{2}\right)&\lesssim \left(\frac{1}{n}+\frac{1}{m}\right)\hat{s}r\max\left\{\log\left(2\alpha^{-1}\right),\sqrt{\log\left(2\alpha^{-1}\right)}\right\}\\
	&\lesssim \left(\frac{1}{n}+\frac{1}{m}\right)\log\left(2\alpha^{-1}\right)\hat{s}r.
\end{align*}

By Cauchy-Schwarz inequality, $\hat{s}^2\leq \tilde{s}^2=\sum_{1\leq i\neq j\leq N}K^2(Z_i,Z_j)/(N(N-1))$. As Lemma \ref{lem:tpk} indicates, with probability at least $1-\delta$,
\begin{align*}
	\tilde{s}^2\leq&\delta^{-1}\max\{\EE K^2(X,X'),\EE K^2(Y,Y')\}
	\leq\delta^{-1}\lambda_{\max}(C_K)\left\|K\right\|_{\infty}\max\{\|p\|_{L_2(\rho)}^2,\|q\|_{L_2(\rho)}^2\}.
\end{align*}

Combining all these results, we conclude that if 
Condition I holds, with probability at least $1-2\delta$,
$$
\hat{q}_{1-\alpha}\lesssim r\log\left(2\alpha^{-1}\right)\left(\frac{1}{n}+\frac{1}{m}\right)\delta^{-\frac{1}{2}}\sqrt{\lambda_{\max}(C_K)\left\|K\right\|_{\infty}\max\{\|p\|_{L_2(\rho)}^2,\|q\|_{L_2(\rho)}^2\}}.
$$
\end{proof}

	The next lemma applies to the adaptive test statistic in the following format:
$$
\tilde{T}=\sup\limits_{K\in\Kcal}\left(\frac{1}{n}+\frac{1}{m}\right)^{-1}\hat{s}^{-1}(K)U_{n,m}(K),
$$
where $\Kcal$ is a finite collection of general reproducing kernels and $\hat{s}^2$ is defined as in (\ref{expr:sample_variance}). 
For $\tilde{T}$, the permuted test statistic is defined accordingly as
$$
\tilde{T}^{\sigma}=\tilde{T}(\bZ_N^{\sigma})=\sup\limits_{K\in\Kcal}\left(\frac{1}{n}+\frac{1}{m}\right)^{-1}\hat{s}^{-1}(K)U_{n,m}^{\sigma}(K).
$$
Here we write $\hat{s}^{-1}$, $U_{n,m}$ and $U_{n,m}^{\sigma}$ as $\hat{s}^{-1}(K)$, $U_{n,m}(K)$ and $U_{n,m}^{\sigma}(K)$ to emphasize their dependence on the reproducing kernel.

The following lemma is a generalization of Lemma \ref{lem:tp2} for adaptive test statistic.
\begin{lemma}\label{lem:tp2_adaptive}
	For any $\alpha,\delta\in (0,1)$, 
	$$
	P\left(\tilde{T}>\hat{q}_{1-\alpha}\right)\geq \sup\limits_{K\in\Kcal}P\left(\EE [U_{n,m}(K)]\geq \sqrt{\delta^{-1}\var[U_{n,m}(K)]}+\left(\frac{1}{n}+\frac{1}{m}\right)\hat{s}(K)\cdot\hat{q}_{1-\alpha}\right)-\delta.
	$$
\end{lemma}

\begin{proof}
	Following similar arguments as in the proof of Lemma \ref{lem:tp2},
	\begin{align*}
		&P\left(\tilde{T}>\hat{q}_{1-\alpha}\right)\\
		=&P\left(\sup\limits_{K\in\Kcal}\left(\frac{1}{n}+\frac{1}{m}\right)^{-1}\hat{s}^{-1}(K)U_{n,m}(K)>\hat{q}_{1-\alpha}\right)\\
		\geq &\sup\limits_{K\in\Kcal}P\left(\left(\frac{1}{n}+\frac{1}{m}\right)^{-1}\hat{s}^{-1}(K)U_{n,m}(K)>\hat{q}_{1-\alpha}\right)\\
		\geq &\sup\limits_{K\in\Kcal}P\left(U_{n,m}(K)-\EE [U_{n,m}(K)]>-\sqrt{\delta^{-1}\var[U_{n,m}(K)]}\right)\\
		&+P\left(\left(\frac{1}{n}+\frac{1}{m}\right)\hat{s}(K)\cdot\hat{q}_{1-\alpha}-\EE [U_{n,m}(K)]\leq -\sqrt{\delta^{-1}\var[U_{n,m}(K)]}\right)-1\\
		\geq &\sup\limits_{K\in\Kcal}P\left(\EE [U_{n,m}(K)]\geq \sqrt{\delta^{-1}\var[U_{n,m}(K)]}+\left(\frac{1}{n}+\frac{1}{m}\right)\hat{s}(K)\cdot\hat{q}_{1-\alpha}\right)-\delta.
	\end{align*}
\end{proof}

\begin{lemma}\label{lem:shat}
	For any $\alpha\in(0,1)$, with probability at least $1-\delta$,
	\begin{align*}
		\hat{s}^2(K)\lesssim& \lambda_{\max}(C_K)\left\|K\right\|_{\infty}\max\{\|p\|_{L_2(\rho)}^2,\|q\|_{L_2(\rho)}^2\}\\
		&+\delta^{-\frac{1}{2}}N^{-\frac{1}{2}}[\lambda_{\max}(C_K)]^{\frac{3}{4}}\left\|K\right\|_{\infty}^{\frac{5}{4}}\max\left\{\|p\|_{L_2(\rho)}^{\frac{3}{2}},\|q\|_{L_2(\rho)}^{\frac{3}{2}}\right\}\\
		&+\delta^{-\frac{1}{2}}N^{-1}[\lambda_{\max}(C_K)]^{\frac{1}{2}}\left\|K\right\|_{\infty}^{\frac{3}{2}}\max\{\|p\|_{L_2(\rho)},\|q\|_{L_2(\rho)}\}.
	\end{align*}
\end{lemma}
\begin{proof}
	Note that $\hat{s}^2(K)\leq \tilde{s}^2(K)=\sum_{1\leq i\neq j\leq N}K^2(Z_i,Z_J)/(N(N-1))$ and by the Chebyshev inequality, with probability at least $1-\delta$,
	$$
	\tilde{s}^2(K)\leq \EE\tilde{s}^2(K)+\sqrt{\delta^{-1}\var[\tilde{s}^2(K)]}.
	$$
	
	First, as already shown in the proof of Lemma \ref{lem:permutation_bd},
	$$
	\EE\tilde{s}^2(K)\leq \max\{\EE K^2(X,X'),\EE K^2(Y,Y')\}
	\leq \lambda_{\max}(C_K)\left\|K\right\|_{\infty}\max\{\|p\|_{L_2(\rho)}^2,\|q\|_{L_2(\rho)}^2\}.$$
	
	Second,
	\begin{align*}
		\var[\tilde{s}^2(K)]\leq  &\frac{1}{N^2(N-1)^2}\left[4\sum\limits_{|\{i,j_1,j_2\}|=3}\EE K^2(Z_i,Z_{j_1})K^2(Z_i,Z_{j_2})+2\sum\limits_{i\neq j}\EE K^4(Z_i,Z_j)\right]\\
		\lesssim &N^{-1}\max\limits_{|\{i,j_1,j_2\}|=3}\EE K^2(Z_i,Z_{j_1})K^2(Z_i,Z_{j_2})+N^{-2}\max\limits_{i\neq j}\EE K^4(Z_i,Z_j).
	\end{align*}
	Note that
	\begin{align*}
		\max\limits_{i\neq j}\EE K^4(Z_i,Z_j)=&\max\{\EE K^4(X,X'),\EE K^4(Y,Y')\}\\
		\leq &\|K\|_{\infty}^2\max\{\EE K^2(X,X'),\EE K^2(Y,Y')\}\\
		\leq &\lambda_{\max}(C_K)\left\|K\right\|_{\infty}^3\max\{\|p\|_{L_2(\rho)}^2,\|q\|_{L_2(\rho)}^2\}.
	\end{align*}
	And
	\begin{align*}
		&\max\limits_{|\{i,j_1,j_2\}|=3}\EE K^2(Z_i,Z_{j_1})K^2(Z_i,Z_{j_2})\\
		\leq &\max\limits_{|\{i,j_1,j_2\}|=3} \sqrt{\EE K^4(Z_i,Z_i')\EE K^2(Z_{j_1},Z_{j_1}')\EE K^2(Z_{j_2},Z_{j_2}')}\\
		\leq &\sqrt{\lambda_{\max}(C_K)\left\|K\right\|_{\infty}^3\max\{\|p\|_{L_2(\rho)}^2,\|q\|_{L_2(\rho)}^2\}}\cdot\lambda_{\max}(C_K)\left\|K\right\|_{\infty}\max\{\|p\|_{L_2(\rho)}^2,\|q\|_{L_2(\rho)}^2\}\\
		=&[\lambda_{\max}(C_K)]^{\frac{3}{2}}\left\|K\right\|_{\infty}^{\frac{5}{2}}\max\{\|p\|_{L_2(\rho)}^3,\|q\|_{L_2(\rho)}^3\}.
	\end{align*}
\end{proof}

The following lemma is a generalization of Lemma \ref{lem:tail_prob_bd} for adaptive test statistic.
\begin{lemma}\label{lem:tail_prob_bd_adaptive}
	Suppose $1\leq m/n\leq r$. Let $F^{-1}(\cdot)$ be the inverse cumulative distribution function of $\tilde{T}^{\sigma}$ given $\bZ_N$. Then for any $\alpha\in(0,1)$,
	$$
	F^{-1}(1-\alpha)\lesssim r\max\left\{\log\left(|\Kcal|\alpha^{-1}\right),\sqrt{\log\left(|\Kcal|\alpha^{-1}\right)}\right\}.
	$$
\end{lemma}
\begin{proof}
	Based on Lemma \ref{lem:tail_prob_bd}, for any $t\geq 0$,
	\begin{align*}
		P_{\sigma}\left(\left.\tilde{T}\geq t\right|\bZ_N\right)=&P_{\sigma}\left(\left.\bigcup\limits_{K\in\Kcal}\left\{\left(\frac{1}{n}+\frac{1}{m}\right)^{-1}\hat{s}^{-1}(K)U_{n,m}^{\sigma}(K)\geq t\right\}\right|\bZ_N\right)\\
		\leq& \sum\limits_{K\in\Kcal}P_{\sigma}\left(\left.\left(\frac{1}{n}+\frac{1}{m}\right)^{-1}\hat{s}^{-1}(K)U_{n,m}^{\sigma}(K)\geq t\right|\bZ_N\right)\\
		\leq &|\Kcal|\exp(-C\min\{(t/r)^2,t/r\}),
	\end{align*}
	from which it follows that $F^{-1}(1-\alpha)\lesssim r\max\left\{\log\left(|\Kcal|\alpha^{-1}\right),\sqrt{\log\left(|\Kcal|\alpha^{-1}\right)}\right\}$.
\end{proof}

The following lemma is a generalization of Lemma \ref{lem:permutation_bd} for adaptive test statistic. Here $\hat{q}_{1-\alpha}$ is the $1-\alpha$ quantile of $\tilde{T}$ based on $\bZ_N$ and the $R$ permuted data $\bZ_N^{\sigma}$.
\begin{lemma}\label{lem:permutation_bd_adpt}
	
	For any $\alpha,\delta\in(0,1)$, if Condition $I$ holds, then given 
	$\bZ_N$, with probability at least $1-\delta$,
	$$
	\hat{q}_{1-\alpha}\lesssim r\log\left(2|\Kcal|\alpha^{-1}\right).
	$$
\end{lemma}
\begin{proof}
	
	For any $\alpha,\delta\in(0,1)$, if Condition I holds, then Lemma \ref{lem:monte_carlo_quantile} ensures that given $\bZ_N$,
	with probability at least $1-\delta$, $\hat{q}_{1-\alpha}\leq F^{-1}\left(1-\frac{\alpha}{2}\right)$.
	
	As Lemma \ref{lem:tail_prob_bd_adaptive} indicates,
	$$
	F^{-1}\left(1-\frac{\alpha}{2}\right)\lesssim  r\max\left\{\log\left(2|\Kcal|\alpha^{-1}\right),\sqrt{\log\left(2|\Kcal|\alpha^{-1}\right)}\right\}\lesssim r\log\left(2|\Kcal|\alpha^{-1}\right).
	$$
	The proof is therefore finished.
\end{proof}

The following lemma is the generalization of Lemma \ref{lem:sk_general} for adaptive test statistic.
\begin{lemma}\label{lem:adapt_general}
	Suppose $1\leq m/n\leq r$. For any $\alpha,\delta\in(0,1)$, if Condition I holds, then there exists a positive constant $C$ such that if
	\begin{align}\label{cond:adapt_general}
		&\MMD_K^2(\PP,\QQ)\notag\\
		\geq&C\left[\delta^{-1}+r\log(2|\Kcal|\alpha^{-1})\right]\left(\frac{1}{n}+\frac{1}{m}\right)\sqrt{\lambda_{\max}(C_K)\left\|K\right\|_{\infty}\max\{\|p\|_{L_2(\rho)}^2,\|q\|_{L_2(\rho)}^2\}}\notag\\
		&+Cr\log(2|\Kcal|\alpha^{-1})\delta^{-\frac{1}{4}}\left(\frac{1}{n}+\frac{1}{m}\right)\biggl\{N^{-\frac{1}{4}}[\lambda_{\max}(C_K)]^{\frac{3}{8}}\left\|K\right\|_{\infty}^{\frac{5}{8}}\max\left\{\|p\|_{L_2(\rho)}^{\frac{3}{4}},\|q\|_{L_2(\rho)}^{\frac{3}{4}}\right\}\notag\\
		&+N^{-\frac{1}{2}}[\lambda_{\max}(C_K)]^{\frac{1}{4}}\left\|K\right\|_{\infty}^{\frac{3}{4}}\max\{\|p\|_{L_2(\rho)}^{\frac{1}{2}},\|q\|_{L_2(\rho)}^{\frac{1}{2}}\}\biggr\}.
	\end{align}
	for some $K\in\Kcal$, it follows that
	$P\left(\tilde{T}>\hat{q}_{1-\alpha}\right)\geq 1-3\delta$.
\end{lemma}

\begin{proof}
	For any $K\in\Kcal$, if $\EE [U_{n,m}(K)]\geq 2\sqrt{\delta^{-1}\var[U_{n,m}(K)]}$, it follows from Lemma \ref{lem:tp2_adaptive} that
	\begin{align*}
		P\left(\tilde{T}>\hat{q}_{1-\alpha}\right)\geq &P\left(\EE [U_{n,m}(K)]\geq \sqrt{\delta^{-1}\var[U_{n,m}(K)]}+\left(\frac{1}{n}+\frac{1}{m}\right)\hat{s}(K)\cdot\hat{q}_{1-\alpha}\right)-\delta\\
		\geq &P\left(\EE [U_{n,m}(K)]\geq 2\left(\frac{1}{n}+\frac{1}{m}\right)\hat{s}(K)\cdot\hat{q}_{1-\alpha}\right)-\delta.
	\end{align*}
	So it remains to show that under (\ref{cond:adapt_general}), $\EE [U_{n,m}(K)]\geq 2\sqrt{\delta^{-1}\var[U_{n,m}(K)]}$ and 
	$$
	P\left(\EE [U_{n,m}(K)]\geq 2\left(\frac{1}{n}+\frac{1}{m}\right)\hat{s}(K)\cdot\hat{q}_{1-\alpha}\right)\geq 1-2\delta.
	$$
	
	First, as already shown in the proof of Lemma \ref{lem:sk_general}, $\EE[U_{n,m}(K)]\geq 2\sqrt{\delta^{-1}\var[U_{n,m}(K)]}$ holds as long as
	\begin{align*}
		\MMD_K^2(\PP,\QQ)\geq C\left(\delta^{-1}+\delta^{-\frac{1}{2}}\right)\sqrt{\left(\frac{1}{n}+\frac{1}{m}\right)^2\lambda_{\max}(C_K)\|K\|_{\infty}\max\left\{\|p\|_{L_2(\rho)}^2,\|q\|_{L_2(\rho)}^2\right\}},
	\end{align*}
	for some sufficiently large positive constant $C$.
	
	Second, considering Lemma \ref{lem:shat} and Lemma \ref{lem:permutation_bd_adpt},
	$$
	P\left(\EE [U_{n,m}(K)]\geq 2\left(\frac{1}{n}+\frac{1}{m}\right)\hat{s}(K)\cdot\hat{q}_{1-\alpha}\right)\geq 1-2\delta,
	$$
	as long as
	\begin{align*}
		\MMD^2_K(\PP,\QQ)\geq &Cr\log(2|\Kcal|\alpha^{-1})\left(\frac{1}{n}+\frac{1}{m}\right)\left\{\sqrt{\lambda_{\max}(C_K)\left\|K\right\|_{\infty}\max\{\|p\|_{L_2(\rho)}^2,\|q\|_{L_2(\rho)}^2\}}\right.\\
		&+\delta^{-\frac{1}{4}}N^{-\frac{1}{4}}[\lambda_{\max}(C_K)]^{\frac{3}{8}}\left\|K\right\|_{\infty}^{\frac{5}{8}}\max\left\{\|p\|_{L_2(\rho)}^{\frac{3}{4}},\|q\|_{L_2(\rho)}^{\frac{3}{4}}\right\}\\
		&\left.+\delta^{-\frac{1}{4}}N^{-\frac{1}{2}}[\lambda_{\max}(C_K)]^{\frac{1}{4}}\left\|K\right\|_{\infty}^{\frac{3}{4}}\max\{\|p\|_{L_2(\rho)}^{\frac{1}{2}},\|q\|_{L_2(\rho)}^{\frac{1}{2}}\}\right\}.
	\end{align*}
	
	The proof is finished by combining these two conditions.
\end{proof}

\bibliographystyle{plainnat}
\bibliography{references}

\begin{thebibliography}{35}
\providecommand{\natexlab}[1]{#1}
\providecommand{\url}[1]{\texttt{#1}}
\expandafter\ifx\csname urlstyle\endcsname\relax
  \providecommand{\doi}[1]{doi: #1}\else
  \providecommand{\doi}{doi: \begingroup \urlstyle{rm}\Url}\fi

\bibitem[Albert et~al.(2022)Albert, Laurent, Marrel, and
  Meynaoui]{albert2022adaptive}
M.~Albert, B.~Laurent, A.~Marrel, and A.~Meynaoui.
\newblock Adaptive test of independence based on {HSIC} measures.
\newblock \emph{The Annals of Statistics}, 50\penalty0 (2):\penalty0 858--879,
  2022.

\bibitem[Bach(2013)]{bach2013sharp}
F.~Bach.
\newblock Sharp analysis of low-rank kernel matrix approximations.
\newblock In \emph{Conference on learning theory}, pages 185--209, Princeton,
  NJ, USA, 2013. PMLR.

\bibitem[Balasubramanian et~al.(2021)Balasubramanian, Li, and
  Yuan]{balasubramanian2021optimality}
K.~Balasubramanian, T.~Li, and M.~Yuan.
\newblock On the optimality of kernel-embedding based goodness-of-fit tests.
\newblock \emph{Journal of Machine Learning Research}, 22\penalty0
  (1):\penalty0 1--45, 2021.

\bibitem[Baraud(2002)]{baraud2002non}
Y.~Baraud.
\newblock Non-asymptotic minimax rates of testing in signal detection.
\newblock \emph{Bernoulli}, 8\penalty0 (5):\penalty0 577--606, 2002.

\bibitem[Caponnetto and De~Vito(2007)]{caponnetto2007optimal}
A.~Caponnetto and E.~De~Vito.
\newblock Optimal rates for the regularized least-squares algorithm.
\newblock \emph{Foundations of Computational Mathematics}, 7:\penalty0
  331--368, 2007.

\bibitem[Cucker and Zhou(2007)]{cucker2007learning}
F.~Cucker and D.~Zhou.
\newblock \emph{Learning theory: an approximation theory viewpoint}, volume~24.
\newblock Cambridge University Press, 2007.

\bibitem[Ermakov(1991)]{ermakov1991minimax}
M.~S. Ermakov.
\newblock Minimax detection of a signal in a {G}aussian white noise.
\newblock \emph{Theory of Probability \& Its Applications}, 35\penalty0
  (4):\penalty0 667--679, 1991.

\bibitem[Fromont et~al.(2012)Fromont, Laurent, Lerasle, and
  Reynaud-Bouret]{fromont2012kernels}
M.~Fromont, B.~Laurent, M.~Lerasle, and P.~Reynaud-Bouret.
\newblock Kernels based tests with non-asymptotic bootstrap approaches for
  two-sample problem.
\newblock In \emph{JMLR: Workshop and Conference Proceedings}, volume~23, pages
  23--1, Edinburgh, Scotland, 2012.

\bibitem[Fromont et~al.(2013)Fromont, Laurent, and
  Reynaud-Bouret]{fromont2013two}
M.~Fromont, B.~Laurent, and P.~Reynaud-Bouret.
\newblock The two-sample problem for {P}oisson processes: Adaptive tests with a
  nonasymptotic wild bootstrap approach.
\newblock \emph{The Annals of Statistics}, 41\penalty0 (3):\penalty0
  1431--1461, 2013.

\bibitem[Gretton et~al.(2012{\natexlab{a}})Gretton, Borgwardt, Rasch,
  Sch{\"o}lkopf, and Smola]{gretton2012kernel}
A.~Gretton, K.~M. Borgwardt, M.~J. Rasch, B.~Sch{\"o}lkopf, and A.~Smola.
\newblock A kernel two-sample test.
\newblock \emph{Journal of Machine Learning Research}, 13\penalty0
  (Mar):\penalty0 723--773, 2012{\natexlab{a}}.

\bibitem[Gretton et~al.(2012{\natexlab{b}})Gretton, Sejdinovic, Strathmann,
  Balakrishnan, Pontil, Fukumizu, and Sriperumbudur]{gretton2012optimal}
A.~Gretton, D.~Sejdinovic, H.~Strathmann, S.~Balakrishnan, M.~Pontil,
  K.~Fukumizu, and B.~K. Sriperumbudur.
\newblock Optimal kernel choice for large-scale two-sample tests.
\newblock In Peter~L. Bartlett, Fernando C.~N. Pereira, Christopher J.~C.
  Burges, Leon Bottou, and Kilian~Q. Weinberger, editors, \emph{Advances in
  Neural Information Processing Systems}, pages 1205--1213. Curran Associates,
  Inc., 2012{\natexlab{b}}.

\bibitem[Harchaoui et~al.(2007)Harchaoui, Bach, and
  Moulines]{harchaoui2009kernel}
Z.~Harchaoui, F.~Bach, and E.~Moulines.
\newblock Testing for homogeneity with kernel {F}isher discriminant analysis.
\newblock In John~C. Platt, Daphne Koller, Yoram Singer, and Sam~T. Roweis,
  editors, \emph{Advances in Neural Information Processing Systems}, pages
  609--616. Curran Associates, Inc., 2007.

\bibitem[Hoeffding(1952)]{hoeffding1952large}
W.~Hoeffding.
\newblock The large-sample power of tests based on permutations of
  observations.
\newblock \emph{The Annals of Mathematical Statistics}, 23\penalty0
  (2):\penalty0 169--192, 1952.

\bibitem[Ingster(1982)]{ingster1982minimax}
Yu.~I. Ingster.
\newblock On the minimax nonparametric detection of signals in white {G}aussian
  noise.
\newblock \emph{Problemy Peredachi Informatsii}, 18\penalty0 (2):\penalty0
  61--73, 1982.

\bibitem[Ingster(1986)]{ingster1986asymptotic}
Yu.~I. Ingster.
\newblock An asymptotic minimax testing of nonparametric hypotheses on the
  density of the distribution of an independent sample.
\newblock \emph{Journal of Mathematical Sciences}, 33\penalty0 (1):\penalty0
  744--758, 1986.

\bibitem[Ingster(1987)]{ingster1987minimax}
Yu.~I. Ingster.
\newblock Minimax testing of nonparametric hypotheses on a distribution density
  in the {$L_p$} metrics.
\newblock \emph{Theory of Probability \& Its Applications}, 31\penalty0
  (2):\penalty0 333--337, 1987.

\bibitem[Ingster(1993)]{ingster1993asymptotically}
Yu.~I. Ingster.
\newblock Asymptotically minimax hypothesis testing for nonparametric
  alternatives. {I, II, III}.
\newblock \emph{Mathematical Methods of Statistics}, 2\penalty0 (2):\penalty0
  85--114, 1993.

\bibitem[Ingster(1995)]{ingster1995minimax}
Yu.~I. Ingster.
\newblock Minimax testing of hypotheses on the distribution density for
  ellipsoids in {$l_p$}.
\newblock \emph{Theory of Probability \& Its Applications}, 39\penalty0
  (3):\penalty0 417--436, 1995.

\bibitem[Ingster(2000)]{ingster2000adaptive}
Yu.~I. Ingster.
\newblock Adaptive chi-square tests.
\newblock \emph{Journal of Mathematical Sciences}, 99\penalty0 (2):\penalty0
  1110--1119, 2000.

\bibitem[Ingster and Suslina(1998)]{ingster1998minimax}
Yu.~I. Ingster and I.~A. Suslina.
\newblock Minimax detection of a signal for {B}esov bodies and balls.
\newblock \emph{Problemy Peredachi Informatsii}, 34\penalty0 (1):\penalty0
  56--68, 1998.

\bibitem[Ingster and Suslina(2000)]{ingster2000minimax}
Yu.~I. Ingster and I.~A. Suslina.
\newblock Minimax nonparametric hypothesis testing for ellipsoids and {B}esov
  bodies.
\newblock \emph{ESAIM: Probability and Statistics}, 4:\penalty0 53--135, 2000.

\bibitem[Ingster and Suslina(2003)]{ingster2003nptest}
Yu.~I. Ingster and I.~A. Suslina.
\newblock \emph{Nonparametric Goodness-of-Fit Testing under Gaussian Models}.
\newblock Springer, New York, NY, 2003.

\bibitem[Kim et~al.(2022)Kim, Balakrishnan, and Wasserman]{kim2022minimax}
I.~Kim, S.~Balakrishnan, and L.~Wasserman.
\newblock Minimax optimality of permutation tests.
\newblock \emph{The Annals of Statistics}, 50\penalty0 (1):\penalty0 225--251,
  2022.

\bibitem[Lehmann and Romano(2005)]{lehmann2005testing}
E.~L. Lehmann and J.~P. Romano.
\newblock \emph{Testing statistical hypotheses}, volume~3.
\newblock Springer, 2005.

\bibitem[Lepski and Spokoiny(1999)]{lepski1999minimax}
O.~V. Lepski and V.~G. Spokoiny.
\newblock Minimax nonparametric hypothesis testing: the case of an
  inhomogeneous alternative.
\newblock \emph{Bernoulli}, 5\penalty0 (2):\penalty0 333--358, 1999.

\bibitem[Li and Yuan(2024)]{li2024optimality}
T.~Li and M.~Yuan.
\newblock On the optimality of {G}aussian kernel based nonparametric tests
  against smooth alternatives.
\newblock \emph{Journal of Machine Learning Research}, 25\penalty0
  (334):\penalty0 1--62, 2024.

\bibitem[Romano and Wolf(2005)]{romano2005exact}
J.~P. Romano and M.~Wolf.
\newblock Exact and approximate stepdown methods for multiple hypothesis
  testing.
\newblock \emph{Journal of the American Statistical Association}, 100\penalty0
  (469):\penalty0 94--108, 2005.

\bibitem[Rudi and Rosasco(2017)]{rudi2017generalization}
A.~Rudi and L.~Rosasco.
\newblock Generalization properties of learning with random features.
\newblock \emph{Advances in Neural Information Processing Systems},
  30:\penalty0 3215--3225, 2017.

\bibitem[Schrab et~al.(2021)Schrab, Kim, Albert, Laurent, Guedj, and
  Gretton]{schrab2021mmd}
A.~Schrab, I.~Kim, M.~Albert, B.~Laurent, B.~Guedj, and A.~Gretton.
\newblock {MMD} aggregated two-sample test.
\newblock \emph{arXiv preprint arXiv:2110.15073}, 2021.

\bibitem[Smale and Zhou(2003)]{smale2003estimating}
S.~Smale and D.~Zhou.
\newblock Estimating the approximation error in learning theory.
\newblock \emph{Analysis and Applications}, 1\penalty0 (01):\penalty0 17--41,
  2003.

\bibitem[Spokoiny(1996)]{spokoiny1996adaptive}
V.~G. Spokoiny.
\newblock Adaptive hypothesis testing using wavelets.
\newblock \emph{The Annals of Statistics}, 24\penalty0 (6):\penalty0
  2477--2498, 1996.

\bibitem[Sriperumbudur et~al.(2010)Sriperumbudur, Gretton, Fukumizu,
  Sch{\"o}lkopf, and Lanckriet]{sriperumbudur2010hilbert}
B.~K. Sriperumbudur, A.~Gretton, K.~Fukumizu, B.~Sch{\"o}lkopf, and
  G.~Lanckriet.
\newblock Hilbert space embeddings and metrics on probability measures.
\newblock \emph{The Journal of Machine Learning Research}, 11:\penalty0
  1517--1561, 2010.

\bibitem[Sutherland et~al.(2017)Sutherland, Tung, Strathmann, De, Ramdas,
  Smola, and Gretton]{sutherland2016generative}
D.~J. Sutherland, H.-Y. Tung, H.~Strathmann, S.~De, A.~Ramdas, A.~Smola, and
  A.~Gretton.
\newblock Generative models and model criticism via optimized maximum mean
  discrepancy.
\newblock In \emph{International Conference on Learning Representations},
  Toulon, France, 2017.

\bibitem[Vershynin(2018)]{vershynin2018high}
R.~Vershynin.
\newblock \emph{High-dimensional probability: An introduction with applications
  in data science}, volume~47.
\newblock Cambridge university press, 2018.

\bibitem[Wahba(1990)]{wahba1990spline}
G.~Wahba.
\newblock \emph{Spline models for observational data}.
\newblock SIAM, 1990.

\end{thebibliography}

\end{document}